\documentclass[11pt,a4paper]{article}
\usepackage[T1]{fontenc}
\usepackage[utf8]{inputenc}
\usepackage{lmodern,microtype}
\usepackage[margin=24mm]{geometry}
\usepackage{amsmath,amssymb,amsthm,mathtools}
\usepackage{booktabs,tabularx,array,graphicx,enumitem,float,placeins,needspace}
\usepackage[round,authoryear]{natbib}
\usepackage{xcolor,fancyhdr}
\usepackage[colorlinks=true,linkcolor=blue!40!black,citecolor=blue!40!black,urlcolor=blue!40!black]{hyperref}
\newtheorem{theorem}{Theorem}[section]
\newtheorem{proposition}[theorem]{Proposition}

\newtheorem{corollary}[theorem]{Corollary}
\theoremstyle{remark}
\newtheorem{remark}[theorem]{Remark}

\floatstyle{ruled}\newfloat{algorithm}{tbp}{loa}\floatname{algorithm}{Algorithm}
\newcommand{\R}{\mathbb R}
\newcommand{\norm}[1]{\lVert#1\rVert}

\newcommand{\clip}{\operatorname{clip}}
\newcommand{\ufb}{\textup{UFB}}
\newcommand{\adbdca}{\textup{A-BDCA}}
\setlist{leftmargin=1.5em,itemsep=2pt,topsep=3pt}
\hypersetup{pdftitle={Secant Acceleration of DC Iterations: Sharp Complexity, Local Convergence and Certified Predictors},pdfauthor={Nguyen Thai An},pdfsubject={DC optimization, full BFGS, square-Dini regularity, sharp complexity comparisons}}
\title{\textbf{Secant Acceleration of DC Iterations}}
\author{Nguyen Thai An\thanks{Department of Mathematics, Hue University of Education, Hue University, Hue City, Vietnam. Corresponding author: \href{mailto:nguyenthaian@hueuni.edu.vn}{\nolinkurl{nguyenthaian@hueuni.edu.vn}}.}}
\date{}

\makeatletter
\AddToHook{env/thebibliography/begin}{%
	\let\@biblabel\NAT@biblabelnum
	\let\@bibsetup\NAT@bibsetnum
}
\makeatother
\begin{document}
\maketitle
\begin{abstract}
For a smooth difference-of-convex (DC) objective, unit-first
Fukushima--BFGS (UFB) takes an exact DC step and applies a BFGS correction
at its endpoint, the DC anchor. This gives a sharp $O(\varepsilon^{-2})$
worst-case stationarity bound. At a nondegenerate minimum, full-memory UFB
converges locally Q-superlinearly under a square-Dini Hessian condition.
On a degenerate quartic, UFB reaches gradient tolerance $\varepsilon$ in
$\Theta(\log(1/\varepsilon))$ updates and the adaptive boosted DC algorithm
(Adaptive BDCA) with fixed quadratic forcing takes $\Theta(\varepsilon^{-2/3})$,
under the stated initialization. Another scalar example favors Adaptive BDCA.
For a quadratic DC component, Screened UFB tests a predictor at the
current iterate and skips the anchor evaluation when a curvature bound
certifies at least the same objective decrease. The local full-memory
result extends to this variant. We fix the numerical parameters of Adaptive BDCA using separate development cases. In a six-family benchmark, UFB used
$19.1\%$ less time than Adaptive BDCA on the 21 of 24 cases where both
met the stationarity and objective-quality criteria. On 16 dense Cauchy
regressions, Screened UFB skipped 133 of 137 anchor evaluations and was
faster than Adaptive BDCA on all 16 cases (geometric mean time ratio
$0.239$). In a separate comparison on the same regressions with identical
column scaling, Screened UFB used $7.5\%$ less time than SciPy L-BFGS
and $4.0\%$ more than Unit-first L-BFGS, which starts Armijo
backtracking at one. The quasi-Newton
experiments retained at most seven secant pairs.
\end{abstract}

\section{Introduction}\label{sec:introduction}
An exact difference-of-convex step can reduce the objective reliably at a
modest computational cost. For $f=g-h$ with differentiable convex
components and strongly convex $g$, its endpoint
\[
     y=T(x)=(\nabla g)^{-1}\nabla h(x)
\]
may require only a diagonal operation, a fixed linear solve or a separable
scalar inversion. The curvature of the chosen $g$ can nevertheless far
exceed that of $f$, so the step can be short in the directions that govern
convergence. The practical question is whether the decrease at $y$ can be
retained while using curvature information to make additional progress.

In unit-first Fukushima--BFGS (UFB) the direction $-B\nabla f(y)$ is
computed at $y$. Backtracking starts from a unit step, and the accepted
segment from $y$ to $x^+$ supplies the BFGS pair. This construction exposes
two distinct costs. Each outer update normally requires gradients at both
$y$ and $x^+$. On a dense regression model each gradient entails another
adjoint product. For a quadratic $g$ we therefore also ask whether the
gradient and value at $x$ can certify a predictor before evaluating the anchor. We call this variant Screened UFB. A useful certificate must preserve the decrease of the
same exact DC step with which the predictor is compared.

\paragraph{Relation to prior work.}
Convex-subproblem and generalized proximal methods of Fukushima and Mine
provide the historical setting \citep{mine1981,fukushima1981}. Nonlinear
preconditioning combined with quasi-Newton acceleration is established
\citep{desterck2018nonlinear,kothari2022nonlinear,kopanicakova2024preconditioning}.
Right preconditioning already motivates placing a curvature correction at
an intermediate point and forming the secant on that correction.
Here the preconditioner is an exact DC map with a quantitative
original-objective decrease. BDCA instead extends the anchor displacement
by a scalar \citep{bdca2018,bdca2020}. Our sharp comparisons specify both
its forcing inequality and, when needed, its self-adaptive trial controller.
Other DC accelerations use extrapolation
\citep{wen2018pdcae,liu2019refinedpdcae,zhang2025preconditioned},
Newton-type subproblems \citep{nakayama2024newton}, or smooth envelopes
\citep{themelis2020dce,liu2017fbe}. ZeroFPR and BELLA use proximal steps
and fast directions in an envelope-based globalization
\citep{themelis2018zerofpr,ahookhosh2021bella}. Tight analyses of DCA
and BDCA \citep{rotaru2025tight,abbaszadeh2026bdcarate} motivate stating
which curvature constants, policies and stopping targets are fixed.

\paragraph{Research questions and results.}
\begin{enumerate}
\item \emph{When does the anchor support a local quasi-Newton rate?}
Theorem~\ref{thm:local-superlinear} proves local attraction and
Q-superlinear convergence of full BFGS from sufficiently close starts
for any fixed positive definite initialization, assuming a nondegenerate
minimum, a locally Lipschitz $\nabla g$ and a square-Dini radial modulus
of $\nabla^2 f$. The anchor controls the locations of accepted secants.
Their squared defects are summable in a classical trace--logdet potential
\citep{byrd1989analysis}. Logarithmic moduli distinguish square-Dini
from ordinary Dini regularity \citep{mazya2011differentiability}.
An explicit trajectory shows why a fixed adjacent Q-order above one
requires more information.
\item \emph{How large can the gain or loss be against scalar boosting?}
A normalized one-dimensional family attains the global exponent two for
both algorithms (Theorem~\ref{thm:global-sharp}). Flat quadratics and a
degenerate quartic isolate the obstruction caused by fixed quadratic
forcing. An analytic example gives Adaptive BDCA the advantage. These are
iteration comparisons for prescribed policies. The scalar secant limits
also connect to the simple- and multiple-root results of \citet{diez2003}.
\item \emph{When is an anchor evaluation dispensable?}
Proposition~\ref{prop:screen} provides an incumbent-based sufficient test,
a cheap rejection test, and an acceptance-dependent stationarity bound.
Corollary~\ref{cor:mixed} identifies the secant origins for which the
full-memory local proof extends. A separate two-value bound certifies
extrapolation \emph{after} a successful correction.
\item \emph{What does the guarantee cost in a limited-memory solver?}
Section~\ref{sec:experiments} compares objective quality, stationarity,
operator counts and elapsed time. Dense Cauchy regression permits a
controlled comparison of column scaling, matrix access, and the predictor
test. We compare UFB and Screened UFB with Adaptive BDCA. Two further comparators use limited-memory secant directions: SciPy L-BFGS uses the SciPy line search, and Unit-first L-BFGS starts Armijo backtracking at one from the current iterate. The latter uses the same secant filter and column scaling as Screened UFB. The computational comparisons use at most seven secant pairs in each quasi-Newton solver.
\end{enumerate}

\section{The unit-first secant correction}
\label{sec:algorithm}

\subsection{Problem class and update}

Let $f=g-h$ on $\R^n$, where $g,h$ are finite, convex and continuously
differentiable. Assume that $g$ is $\mu_g$-strongly convex, $\mu_g>0$;
write $\mu_h\ge0$ for a strong-convexity modulus of $h$. The initial
sublevel set has a finite lower bound $f_{\inf}$. The exact DCA map is
\begin{equation}
 T(x)=\arg\min_z\{g(z)-\nabla h(x)^\top z\}
       =(\nabla g)^{-1}\nabla h(x).
 \label{eq:dca-map}
\end{equation}
Strong convexity makes this map well defined and single valued. Exactness
is structural: the applications use diagonal operations, fixed linear
solves, transforms or separable scalar inversions. A costly inner convex
optimization is not assigned unit computational cost.

For a positive definite inverse metric $B_k$, one UFB update is
\begin{equation}
\boxed{\quad
 y_k=T(x_k),\quad p_k=-B_k\nabla f(y_k),\quad
 x_{k+1}=y_k+\operatorname{Armijo}_1(f;y_k,p_k)p_k.\quad}
\label{eq:ufb-core}
\end{equation}
The operator $\operatorname{Armijo}_1$ tests $1,\beta,\beta^2,\ldots$
and accepts the first $t>0$ for which
\begin{equation}
 f(y_k+tp_k)\le f(y_k)+ct\nabla f(y_k)^\top p_k,
 \qquad 0<c<1/2,\quad0<\beta<1.
 \label{eq:armijo}
\end{equation}
The actual correction pair is
\begin{equation}
 s_k=x_{k+1}-y_k,\qquad
 q_k=\nabla f(x_{k+1})-\nabla f(y_k).
 \label{eq:true-pair}
\end{equation}
Thus $s_k$ differs from both the DCA displacement $d_k=y_k-x_k$ and the
outer displacement $x_{k+1}-x_k$. This convention defines anchored UFB throughout the paper. Algorithm~\ref{alg:screen} will specify its pair separately when a predictor passes.

\begin{algorithm}[htbp]
\caption{Unit-first Fukushima--BFGS (UFB)}
\label{alg:ufb}
\textbf{Input:} $x_0$, a positive definite initial inverse metric,
$c\in(0,1/2)$, $\beta\in(0,1)$, and a stationarity tolerance.
\begin{enumerate}[label=\arabic*.,leftmargin=1.7em]
\item Return $x_k$ if its stopping test holds; otherwise compute $y_k=T(x_k)$.
      Return $y_k$ if $\nabla f(y_k)=0$.
\item Form $p_k=-B_k\nabla f(y_k)$ and determine $t_k$ by
      \eqref{eq:armijo}, starting from $t=1$.
\item Set $x_{k+1}=y_k+t_kp_k$ and form the true pair \eqref{eq:true-pair}.
\item If $s_k^\top q_k>0$, update full BFGS or insert the pair into
      limited memory. Otherwise keep the current full metric or memory.
      Continue with $k\leftarrow k+1$.
\end{enumerate}
\end{algorithm}

We count completed outer updates and test the incumbent sequence; a
stationary anchor returned as the answer is the next incumbent. The exact
stationarity count is
$N_\varepsilon=\min\{k\ge0:\norm{\nabla f(x_k)}\le\varepsilon\}$.
A trial that fails Armijo is not an incumbent. Metric-normalized stopping
in the numerical study is specified separately. All asymptotic assertions
concern exact arithmetic with zero stopping tolerance, or mathematical
continuation beyond a positive numerical stopping test.

\subsection{Full and limited-memory metrics}

Full BFGS uses $\rho_k=(s_k^\top q_k)^{-1}$ and
\begin{equation}
 B_{k+1}=(I-\rho_ks_kq_k^\top)B_k(I-\rho_kq_ks_k^\top)
                  +\rho_ks_ks_k^\top.
 \label{eq:inverse-bfgs}
\end{equation}
Positive curvature preserves positive definiteness. Dense storage and
arithmetic are $O(n^2)$ per update. This is the policy of the local
superlinear theorem.

For large problems, UFB uses the standard two-loop L-BFGS recursion
\citep{liu1989lbfgs}, with capacity $m$ and base inverse metric
$\gamma_k D^{-1}$ for a fixed $D\succ0$. The default choice is the reference metric $D=P$. Section~\ref{sec:cauchy-method} also uses a column scale while keeping the anchor fixed. The newest admitted pair sets
\begin{equation}
 \gamma_k=\clip\left(\frac{s^\top q}{q^\top D^{-1}q},10^{-8},10^8\right);
 \qquad \gamma_k=1\text{ for empty memory}.
 \label{eq:base-scale}
\end{equation}
The implementation uses $m=7$, $c=10^{-4}$, $\beta=1/2$, and admits
finite pairs satisfying $s^\top q>10^{-12}\norm{s}\norm{q}$. It caches
$(s,q,D^{-1}q)$, so its correction memory is $3mn+O(n)$ scalars.
An uncached recursion needs $2mn+O(n)$ scalars but more fixed-metric
applications. Each direction costs $O(mn)$ plus its structured metric
action; anchor and derivative work are additional. A finite-precision
invalid direction is reset to $-D^{-1}\nabla f(y_k)$. Exhausting 80 trials
or losing a representable correction returns the anchor without a pair.
These fallbacks retain the DCA decrease. They are not assumptions of the
uncapped full-BFGS local theorem.

Unit-first search is adaptive through both the current secant metric and
backtracking. A previously accepted scalar need not be appropriate for a
different metric. Restarting at one also allows recovery after a short
step. In one dimension, every admitted positive pair sets $B_{k+1}=s_k/q_k$
for full BFGS and for L-BFGS retaining that pair. This observation is used
in the exact examples below; it does not transfer a full-memory theorem
to general fixed-memory iterations.

\subsection{Comparison with Adaptive BDCA}

The adaptive boosted DC algorithm (Adaptive BDCA, denoted by $\adbdca$ in iteration bounds) uses the same incumbent stopping rule and exact anchor. It
returns $y_k$ whenever $\nabla f(y_k)=0$ before any positive search;
otherwise it accepts
\begin{equation}
 x_{k+1}=y_k+\lambda_kd_k,\qquad
 f(x_{k+1})\le f(y_k)-\alpha\lambda_k^2\norm{d_k}^2,
 \quad\lambda_k\ge0,
 \label{eq:bdca-forcing}
\end{equation}
with a fixed $\alpha>0$. We instantiate the self-adaptive strategy of
\citet{bdca2020} with a first pure DCA update and a first positive trial
$2$. Later trials double the last accepted scalar after two successive
unreduced acceptances, otherwise reusing it; backtracking reduces the
trial geometrically. The first positive trial $2$ is a parameter choice
of this study. We distinguish the forcing coefficient $\alpha$ from the
adaptive trial length. Proofs using only \eqref{eq:bdca-forcing} apply to
any such controller; statements requiring this controller say so explicitly.

The stationary-anchor return makes positive backtracking well defined
even when $\mu_h=0$. To see this, write
$D_h(v,u)=h(v)-h(u)-\nabla h(u)^\top(v-u)\ge0$. The anchor equation gives
\[
 \nabla f(y)^\top d
 =-\bigl(D_h(y,x)+D_h(x,y)\bigr),\qquad d=y-x.
\]
If this slope were zero, both gaps would vanish. Equality in the
supporting-plane inequality based at $x$ makes $\nabla h(x)$ a
subgradient at $y$; differentiability then gives
$\nabla h(x)=\nabla h(y)$ and hence $\nabla f(y)=0$. Every remaining
anchor therefore has strictly negative slope. Its linear decrease
dominates $\alpha\lambda^2\norm d^2$ for sufficiently small positive
$\lambda$, proving finite geometric backtracking, without a uniform bound
on the number of reductions. The separation families and numerical models
below have $\mu_h>0$; there a stationary anchor forces $x=y$
by strong monotonicity of $\nabla h$, so the incumbent test already stops.

For a quadratic objective with Hessian $H$ and quadratic $g$ with Hessian
$G$, DCA has iteration matrix $I-G^{-1}H$. A unit UFB correction has
matrix $(I-B_kH)(I-G^{-1}H)$, whereas a BDCA boost has matrix
$I-(1+\lambda_k)G^{-1}H$. The matrix correction can compensate for
different objective curvatures; scalar extrapolation retains the DCA
direction. These identities motivate, but do not by themselves prove,
the separations established next.

\section{Descent and local secant acceleration}
\label{sec:theory}

Let $g,h:\mathbb R^n\to\mathbb R$ be continuously differentiable and
convex, with strong-convexity moduli $\mu_g>0$ and $\mu_h\ge0$.
Write $a_D=(\mu_g+\mu_h)/2$ and $f=g-h$. Strong convexity makes the
exact anchor $y_k=\arg\min_z\{g(z)-\nabla h(x_k)^\top z\}$ unique and
ensures $\nabla g(y_k)=\nabla h(x_k)$. The following guarantee only
requires the final correction to satisfy $f(x_{k+1})\le f(y_k)$.

\begin{proposition}[Descent, critical cluster points, and outer complexity]
\label{prop:dc-floor}
At every iteration with a positive definite inverse metric, uncapped
Armijo backtracking terminates whenever $\nabla f(y_k)\ne0$, and
\begin{equation}
 f(x_k)-f(x_{k+1})\ge a_D\|d_k\|^2,
 \qquad d_k=y_k-x_k.
 \label{eq:dc-floor}
\end{equation}
If the objective values are bounded below, then
$\sum_k\|d_k\|^2<\infty$ and every cluster point of $(x_k)$ is
stationary. If $\nabla g$ is $L_g$-Lipschitz on the anchor segments and
$\Delta=f(x_0)-f_{\inf}$, then
\begin{equation}
 \min_{0\le k<N}\|\nabla f(x_k)\|^2
 \le \frac{L_g^2\Delta}{a_DN}.
 \label{eq:global-complexity}
\end{equation}
The descent, cluster-point and complexity conclusions also hold for a
finite-search implementation that returns the anchor whenever its
correction fails.
\end{proposition}
\begin{proof}
Adding the strong-convexity inequalities for $g$ and $h$, using
$\nabla g(y_k)=\nabla h(x_k)$, gives
$f(x_k)-f(y_k)\ge a_D\|d_k\|^2$. A nonzero direction
$p_k=-B_k\nabla f(y_k)$ satisfies
$\nabla f(y_k)^\top p_k<0$, so differentiability gives finite Armijo
termination. Value safety yields~\eqref{eq:dc-floor}; telescoping gives
square summability. If $x_{k_j}\to\bar x$, then $y_{k_j}\to\bar x$ and
$\nabla g(y_{k_j})=\nabla h(x_{k_j})$ implies $\nabla f(\bar x)=0$.
Finally,
\begin{equation}
 \nabla f(x_k)=\nabla g(x_k)-\nabla g(y_k),\qquad
 \|\nabla f(x_k)\|\le L_g\|d_k\|,
 \label{eq:gradient-anchor}
\end{equation}
proves~\eqref{eq:global-complexity} after summation.
\end{proof}

The bound counts outer updates and controls the smallest incumbent gradient on a prefix. It uses first derivatives and value safety for arbitrary positive definite metrics. In particular, any step with a verified value below that of the mathematical anchor inherits the same bound, even if the anchor was omitted from the computation (Section~\ref{sec:screen}). Convergence of a bounded sequence to a single point requires additional hypotheses.

\subsection{A square-Dini condition on the objective Hessian}

For a stationary point $x_*$ with $H_*:=\nabla^2f(x_*)\succ0$, define
on a sufficiently small Euclidean ball
\begin{equation}
 \omega(r)=\sup_{\|z-x_*\|\le r}
 \bigl\|H_*^{-1/2}(\nabla^2f(z)-H_*)H_*^{-1/2}\bigr\|.
 \label{eq:radial-modulus}
\end{equation}
The square-Dini condition is
\begin{equation}
 \int_0^R\frac{\omega(r)^2}{r}\,dr<\infty.
 \label{eq:square-dini}
\end{equation}
It is satisfied by every positive H\"older exponent, including a Lipschitz
Hessian. Only $f$ needs a local Hessian; separate second derivatives of
$g$ and $h$ are not assumed. The condition will be used as a sufficient
regularity hypothesis, not a necessary convergence criterion.

\begin{theorem}[Local attraction and superlinear full-BFGS corrections]
\label{thm:local-superlinear}
\label{thm:local-attraction}
In addition to the standing smooth DC assumptions, suppose that near
$x_*$, $f\in C^2$, $\nabla f(x_*)=0$, $H_*\succ0$, $\nabla g$ is
Lipschitz, and~\eqref{eq:square-dini} holds. Fix any $C_0=B_0^{-1}\succ0$.
Use exact anchors, uncapped unit-first Armijo with $0<c<1/2$, and full
BFGS applied to every positive true correction pair, without resets:
\begin{equation}
 C_{k+1}=C_k-
 \frac{C_ks_ks_k^\top C_k}{s_k^\top C_ks_k}
 +\frac{q_kq_k^\top}{q_k^\top s_k},
 \quad s_k=x_{k+1}-y_k,\quad
 q_k=\nabla f(x_{k+1})-\nabla f(y_k).
 \label{eq:full-bfgs-update}
\end{equation}
There is a neighborhood $U$ of $x_*$ such that every $x_0\in U$ either
reaches $x_*$ in finitely many iterations or converges Q-superlinearly:
\begin{equation}
 \frac{\|x_{k+1}-x_*\|}{\|x_k-x_*\|}\longrightarrow0.
 \label{eq:local-superlinear}
\end{equation}
All sufficiently late unit trials are accepted. The same conclusion
holds for any sequence already converging to $x_*$ whose tail satisfies
these exact-anchor, memory and search assumptions. The neighborhood may
depend on $C_0$; no prior closeness of $C_0$ to $H_*$ is required.
\end{theorem}

\begin{proof}
We first record the potential identity and its error estimate, then use
them to trap all iterates before deriving directional accuracy.

\emph{Potential identity.}
Set $A_k=H_*^{-1/2}C_kH_*^{-1/2}$ and
$\Psi(A)=\operatorname{tr}A-\log\det A-n$. For a nonzero pair, write
\[
 v_k=\frac{H_*^{1/2}s_k}{\|H_*^{1/2}s_k\|},\qquad
 \frac{H_*^{-1/2}q_k}{\|H_*^{1/2}s_k\|}
       =\theta_kv_k+w_k,\quad v_k^\top w_k=0,
\]
and set $a_k=v_k^\top A_kv_k$ and
$b_k=\|A_kv_k\|^2/a_k$. The trace and determinant formulas for BFGS give
\begin{align}
 \Psi(A_{k+1})-\Psi(A_k)
 ={}&-(b_k-a_k)-(a_k-1-\log a_k)\notag\\
 &+\theta_k-1-\log\theta_k+
                    \frac{\|w_k\|^2}{\theta_k}.
 \label{eq:potential-identity}
\end{align}
Both quantities preceded by minus signs are nonnegative. If
\[
 \epsilon_k:=
 \frac{\|H_*^{-1/2}(q_k-H_*s_k)\|}
      {\|H_*^{1/2}s_k\|}\le\frac12,
\]
then $|\theta_k-1|,\|w_k\|\le\epsilon_k$ and the last line of
\eqref{eq:potential-identity} is at most $4\epsilon_k^2$. If the
correction segment lies in the local ball, integration of the Hessian
along that segment gives
\begin{equation}
 \epsilon_k\le
 \omega\!\left(\max\{\|y_k-x_*\|,\|x_{k+1}-x_*\|\}\right).
 \label{eq:secant-modulus}
\end{equation}

\emph{A metric-independent decrease on local prefixes.}
Choose $R>0$ so that, on $\overline B_R(x_*)$,
$mI\preceq\nabla^2f\preceq LI$, $\nabla g$ is $L_g$-Lipschitz, and
$\omega(R)\le1/2$. Put
\[
 K=1+L/\mu_g,\qquad
 \rho=1-\min\{2a_Dm/L_g^2,1/2\},\qquad \zeta=\sqrt\rho\in(0,1).
\]
Whenever the incumbent, anchor, and accepted point are local,
strong convexity gives
$\|\nabla f(x_k)\|^2\ge2m\Delta_k$, where
$\Delta_k=f(x_k)-f(x_*)$. Equations~\eqref{eq:dc-floor} and
\eqref{eq:gradient-anchor} imply
\begin{equation}
 \Delta_{k+1}\le\rho\Delta_k,\qquad
 \|x_k-x_*\|\le\sqrt{2\Delta_0/m}\,\zeta^k.
 \label{eq:prefix-geometric}
\end{equation}
Global strong monotonicity of $\nabla g$ also gives, before assuming
that the anchor is local,
\begin{equation}
 \|y_k-x_k\|\le\frac{\|\nabla f(x_k)\|}{\mu_g},\qquad
 \|y_k-x_*\|\le K\|x_k-x_*\|.
 \label{eq:local-anchor-bound}
\end{equation}

\emph{Local trapping without assuming metric bounds.}
For the nondecreasing modulus $\omega$, define
\[
 \Omega(r)=\sum_{j=0}^\infty\omega(r\zeta^j)^2
 \le \omega(r)^2+
 \frac1{\log(1/\zeta)}\int_0^r\frac{\omega(t)^2}{t}\,dt.
\]
Thus $\Omega(r)<\infty$ and $\Omega(r)\to0$ as $r\downarrow0$.
The inequality follows by integrating over the intervals
$[r\zeta^j,r\zeta^{j-1}]$, $j\ge1$.
With $P_0=\Psi(A_0)$, the potential sublevel has the finite bound
\[
 M=\max_{\substack{A\succ0\\\Psi(A)\le P_0+1}}
       \|H_*^{-1/2}A^{-1}H_*^{-1/2}\|<\infty,
\]
because $t-1-\log t$ diverges at both ends of $(0,\infty)$.
Choose the start sufficiently close that, with
$\delta=\sqrt{2\Delta_0/m}$,
\begin{equation}
 4\Omega(K\delta)<1,\qquad K(1+ML)\delta<R.
 \label{eq:sd-trapping-budget}
\end{equation}
These strict inequalities hold throughout a neighborhood of $x_*$.

Assume a finite prefix has stayed in the ball. By
\eqref{eq:secant-modulus}, \eqref{eq:prefix-geometric}, and
\eqref{eq:local-anchor-bound}, its admitted
pairs satisfy $\epsilon_j\le\omega(K\delta\zeta^j)$. Hence
\eqref{eq:potential-identity} gives
$\Psi(A_k)\le P_0+4\Omega(K\delta)<P_0+1$, so $\|B_k\|\le M$
\emph{before} the next trial. Equation~\eqref{eq:local-anchor-bound}
places $y_k$ in the ball. Every unit or backtracking trial satisfies
\[
 \|y_k+tp_k-x_*\|
 \le(1+ML)K\delta\zeta^k<R,\qquad0\le t\le1.
\]
The search terminates locally and preserves the DC floor. Its nonzero
secant has $q_k^\top s_k\ge m\|s_k\|^2>0$, so the full update is
valid. The same estimates apply to the enlarged prefix. Induction starts
at $k=0$ and proves trapping, geometric objective decrease, and
$\sum_k\epsilon_k^2<\infty$. In particular $x_k\to x_*$.

\emph{Directional accuracy, unit acceptance, and the final rate.}
The potential is bounded above and below. Summing
\eqref{eq:potential-identity} gives
$a_k\to1$ and $b_k-a_k\to0$, while its sublevel bounds all eigenvalues
of $A_k$ above and away from zero. Consequently
\begin{equation}
 \|(A_k-I)v_k\|^2
 =a_k(b_k-a_k)+(a_k-1)^2\longrightarrow0.
 \label{eq:directional-consistency}
\end{equation}
Since $s_k=t_kp_k$ with $t_k>0$, this is directional consistency along
$p_k$, established before unit acceptance. The equation
$C_kp_k=-\nabla f(y_k)$, bounded inverse metrics, and continuity of the
Hessian now imply
\[
 \|p_k\|=O(\|y_k-x_*\|),\qquad
 y_k+p_k-x_*=o(\|y_k-x_*\|).
\]
Taylor expansion yields
\[
 f(y_k+p_k)-f(y_k)=-\tfrac12p_k^\top H_*p_k+o(\|p_k\|^2),\qquad
 \nabla f(y_k)^\top p_k=-p_k^\top H_*p_k+o(\|p_k\|^2).
\]
Because $c<1/2$, the unit step is eventually accepted. Combining the
unit-point estimate with~\eqref{eq:local-anchor-bound} proves
\eqref{eq:local-superlinear}. A stationary local anchor equals $x_*$,
which gives the finite-termination alternative. For a tail already
converging to $x_*$, its incumbents and anchors eventually lie in the ball;
\eqref{eq:prefix-geometric} then gives summable secant defects directly,
and the same potential and directional argument applies.
\end{proof}

The trace--logdet device is classical \citep{byrd1989analysis}; the role
of the DC anchor here is to supply the geometric decrease that makes the
square-Dini secant errors summable. The rate is a theorem for full BFGS
with the stated pair policy. It is not a generic superlinear theorem for
fixed-memory L-BFGS, indefinite resets, or permanent rejection of positive
pairs. Q-superlinear convergence does not assert a fixed power such as
Q-quadratic convergence.

\begin{remark}[Logarithmic moduli: strict enlargement and sharp rate limits]
\label{rem:log-modulus}
For $p>0$, let $\ell_p(0)=0$,
$\ell_p(t)=[\log(e/t)]^{-p}$ for $0<t\le1$, and $\ell_p(t)=1$ for
$t\ge1$. Define
\[
 f_p(x)=\tfrac12x^2+
        \int_0^{|x|}(|x|-t)\ell_p(t)\,dt,
 \qquad h(x)=\tfrac\tau2x^2,\qquad g=f_p+h,\quad\tau>0.
\]
Then $f_p\in C^2(\mathbb R)$,
$f_p''(x)=1+\ell_p(|x|)$, and both DC components are strongly convex.
The modulus at zero is exactly $\omega(r)=\ell_p(r)$ for $r\le1$.
Substitution $u=\log(e/r)$ shows
\[
 \int_0^1\frac{\omega(r)^2}{r}\,dr<\infty
 \iff p>\tfrac12,\qquad
 \int_0^1\frac{\omega(r)}r\,dr<\infty\iff p>1.
\]
The Hessian has no positive H\"older exponent at zero. Thus $1/2<p\le1$ is a
concrete class covered by Theorem~\ref{thm:local-superlinear}, but by
neither Lipschitz-Hessian nor ordinary-Dini assumptions.

The square-Dini condition is nevertheless not necessary for individual
UFB convergence. For every $p>0$, start with $0<x_0<1$ and
$C_0\ge f_p''(x_0)$. Since $f_p''$ is increasing on $(0,1)$, induction
gives $0<x_{k+1}<y_k<x_k$, acceptance of every unit step, and
$C_{k+1}\ge f_p''(x_{k+1})$. Indeed, $f_p''\le C_k$ on
$[x_{k+1},y_k]$ gives a decrease of at least
$f_p'(y_k)^2/(2C_k)$, which satisfies Armijo for $c<1/2$. The anchor satisfies
$y_k\le\tau x_k/(1+\tau)$, so $x_k\to0$ and the scalar secant
$C_k\to1$. Hence
$x_{k+1}/y_k=1-f_p'(y_k)/(C_ky_k)\to0$, proving Q-superlinear
convergence even when $0<p\le1/2$ violates~\eqref{eq:square-dini}.

The qualitative rate cannot be strengthened to any fixed Q-order greater
than one, even within the square-Dini class. Set
$m_p(x)=x^{-1}\int_0^x\ell_p(t)\,dt$. Integration by parts and restriction
to $[x/2,x]$ give
\[
 \ell_p(x)-m_p(x)=p\,m_{p+1}(x)
 \ge \frac p2[\log(e/x)+\log2]^{-p-1}.
\]
For $k\ge1$, the true secants satisfy
$1+\ell_p(x_k)\le C_k\le2$, while the anchor obeys
$y_k/x_k\ge\tau/(\tau+2)$. Since $m_p$ is increasing,
\[
 \frac{x_{k+1}}{x_k}
 =\frac{y_k}{x_k}\frac{C_k-1-m_p(y_k)}{C_k}
 \ge \frac{\tau p}{4(\tau+2)}
       [\log(e/x_k)+\log2]^{-p-1}.
\]
Consequently $x_{k+1}/x_k^{1+\delta}\to\infty$ for every $\delta>0$,
although $x_{k+1}/x_k\to0$. Choosing any $p>1/2$ proves the stated
limitation under the theorem's own regularity assumptions.
\end{remark}

Related limits on adjacent-iterate Q-orders have classical and recent
precedents. \citet{yuan1984} constructed exact-line-search variable-metric
examples with Q-orders $1+1/N$ for arbitrarily large integers $N$, giving
an infimum of one across a family. The preprint of
\citet{liu2026minimum} constructs a single exact-line-search BFGS
trajectory on a $C^\infty$ strongly convex objective in dimension at least
two that is Q-superlinear but admits no fixed adjacent Q-power above one.
Remark~\ref{rem:log-modulus} establishes its own trajectory-specific lower
bound for scalar UFB, with a DC anchor, Armijo search and a logarithmic
Hessian modulus. These distinct settings separate the general rate
phenomenon from its realization by the present iteration.

\subsection{Finite searches and optional extrapolation}

A fixed trial cap can change the local rate. On
$f(x)=x^2/2$, $g(x)=x^2$, $h(x)=x^2/2$, and $C_0=\delta>0$, the
anchor is $y=x/2$ and Armijo accepts $y-ty/\delta$ exactly when
$t\le2(1-c)\delta$. If only $K$ trials are allowed and
$\delta<\beta^{K-1}/[2(1-c)]$, every trial fails. Returning the anchor
without a pair leaves $C_k=\delta$ and gives $x_k=2^{-k}x_0$.
Thus a capped implementation needs an eventual-no-cap condition or a
separately established recovery mechanism to inherit the local theorem.

The theorem also permits a bounded extension after a successful unit
trial: accept $x_{k+1}=y_k+t_kp_k$ with $1\le t_k\le\Lambda<\infty$
only when $f(x_{k+1})\le f(y_k+p_k)$, and store the actual pair.
Indeed, replace $1+ML$ in~\eqref{eq:sd-trapping-budget} by
$1+\Lambda ML$. The same defect and potential proof applies. The unit
point has objective gap $o(\|y_k-x_*\|^2)$; the value comparison and
local quadratic growth imply
$\|x_{k+1}-x_*\|=o(\|y_k-x_*\|)$ as required.

\section{Sharp complexity and bidirectional separations}
\label{sec:sharp}

All statements in this section concern exact arithmetic and completed outer
updates. The full and limited-memory scalar UFB methods coincide whenever
the newest positive correction pair is retained. The forcing coefficient
$\alpha>0$ is fixed during every Adaptive BDCA run. A complexity class must
specify the constants held fixed: relative-gradient reduction as curvature
vanishes differs from absolute stationarity at fixed initial value gap.

The relevant comparison changes with the target. For the normalized class
below, absolute stationarity fixes the worst-case exponent. In
Theorem~\ref{thm:quadratic-separation}, relative gradient reduction exposes
a curvature-dependent separation even if the initial gradient is small.
Theorem~\ref{thm:quartic-separation} returns to absolute stationarity on
a single degenerate model. All three apply to the anchored UFB sequence.
A predictor accepted at the incumbent can change that sequence, so its
iteration counts require separate analysis.

\subsection{A normalized global worst case}

Let $\mathcal C$ consist of one-dimensional smooth DC instances with
$\Delta=f(x_0)-f_{\inf}\le1$, $L_g\le2$, $\mu_g\ge2$, and
$\mu_h\ge1$, where $L_g$ is a Lipschitz constant for $\nabla g$ on every
anchor segment.
Fix all line-search parameters and the scalar UFB initialization $B_0=1/2$.
The first-order safeguard gives $N_\varepsilon\le
\lfloor8/(3\varepsilon^2)\rfloor$. The following one-dimensional family
proves that its exponent cannot be improved for either stated method.

\begin{theorem}[Sharp global stationarity exponent]
\label{thm:global-sharp}
For $0<\eta\le1$, define
\begin{equation}
 f_\eta(x)=\begin{cases}\frac12(x+\eta)^2,&x\le0,\\
 \eta x+\frac12\eta^2,&x\ge0,\end{cases}\qquad
 g(x)=x^2,\quad h_\eta=g-f_\eta,\quad
 x_0=\eta^{-1}-\eta/2.
 \label{eq:plateau}
\end{equation}
This family has $\Delta=1$, $\mu_g=L_g=2$, $\mu_h=1$, and a globally
$1$-Lipschitz objective gradient. For $\varepsilon=\eta/2$, UFB has
\begin{equation}
 N_\varepsilon^{\ufb}=\left\lceil\eta^{-2}\right\rceil
 =\left\lceil\frac1{4\varepsilon^2}\right\rceil,
 \label{eq:plateau-exact}
\end{equation}
whereas every Adaptive BDCA controller respecting
\eqref{eq:bdca-forcing} satisfies
\begin{equation}
 N_\varepsilon^{\adbdca}\ge
 \left\lfloor\frac{\eta^{-2}-1}{1/2+1/\alpha}\right\rfloor+1.
 \label{eq:plateau-bdca}
\end{equation}
Consequently, for the fixed policies and initializations above,
\begin{equation}
 \sup_{\mathcal C}N_\varepsilon^{\ufb}=\Theta(\varepsilon^{-2}),
 \qquad
 \sup_{\mathcal C}N_\varepsilon^{\adbdca}=\Theta(\varepsilon^{-2}).
 \label{eq:sharp-theta}
\end{equation}
\end{theorem}
\begin{proof}
The unique minimizer is $-\eta$, with value zero. Direct differentiation
gives all stated constants and $f_\eta(x_0)=1$. On the affine tail,
$y=x-\eta/2$. While $x\ge\eta$, UFB accepts its unit step and gives
$x^+=x-\eta$. Its correction gradient difference is zero, so the pair
is skipped and $B=1/2$ remains unchanged.

Write $A=x_0/\eta=\eta^{-2}-1/2$, $m=\lfloor A\rfloor$ and
$r=A-m\in[0,1)$. The first $m$ updates give $x_m=r\eta\ge0$, with
gradient $\eta>\varepsilon$. The next unit correction is accepted by
global smoothness. If $r\le1/2$, its point and gradient are
$x_{m+1}=\eta(r/2-3/4)$ and $f_\eta'(x_{m+1})=\eta(r/2+1/4)\le
\eta/2$. If $r>1/2$, they are $x_{m+1}=\eta(r-1)$ and
$f_\eta'(x_{m+1})=r\eta>\eta/2$. In the latter case the next anchor
has gradient $r\eta/2<\eta/2$; every correction trial lies on the negative
quadratic side, so any accepted value-safe correction or anchor fallback
also meets the target. Thus
$N_\varepsilon=m+1+\mathbf1_{\{r>1/2\}}=\lceil\eta^{-2}\rceil$.

For Adaptive BDCA, whenever $x\ge\eta/2$ the anchor is nonnegative and
$d=-\eta/2$. Convexity gives
$f_\eta(y+\lambda d)\ge f_\eta(y)-\lambda\eta^2/2$, even when the
trial leaves the tail. Combined with the forcing test, this implies
$\lambda\le2/\alpha$ for every accepted positive boost. Hence
$x^+\ge x-\eta(1/2+1/\alpha)$. If $J$ is the first incumbent index
with $x_J<\eta/2$, then
$J>(x_0-\eta/2)/[\eta(1/2+1/\alpha)]$ and
$N_\varepsilon\ge J$, proving \eqref{eq:plateau-bdca}. The common upper
bound completes \eqref{eq:sharp-theta}.
\end{proof}

The lower examples fix dimension, first-order regularity, initial metric
and objective gap. Their initial distance grows as $\eta\downarrow0$;
a separately fixed distance bound defines another class. Equation
\eqref{eq:sharp-theta} identifies the exponent, not the optimal universal
leading constant. Nor is it a lower bound against every first-order method:
the exact DCA map is additional structural access, whose cost must be
specified before comparison with oracle lower bounds \citep{carmon2020}.

For the doubling/halving controller of Adaptive BDCA, let $\Lambda$ be the largest
trial-grid value not exceeding $2/\alpha$, with an inactive safety ceiling.
After a finite startup, independent of $\varepsilon$, all boosts on the
tail equal $\Lambda$. At the first exit, the remaining objective gap is
$O_\alpha(\eta^2)$, so the common stationarity bound leaves only
$O_\alpha(1)$ updates at tolerance $\eta/2$. This bounded exit phase gives
\begin{equation}
 N_\varepsilon^{\adbdca}
 =\frac{\varepsilon^{-2}}{2(1+\Lambda)}+O(1),\qquad
 N_\varepsilon^{\ufb}=\tfrac14\varepsilon^{-2}+O(1).
 \label{eq:plateau-constants}
\end{equation}
Thus scalar extrapolation can substantially improve the constant on this
family. This trial-grid constant is specific to doubling and halving;
the controller-independent lower bound is not.

\paragraph{The obstruction persists with a smooth Hessian.}
Define
\[
 F(x)=\begin{cases}
 \frac12(x+2)^2,&x\le-2,\\
 2u^2-u^4+\frac25u^5,\quad u=(x+2)/2,&-2\le x\le0,\\
 x+\frac75,&x\ge0.
 \end{cases}
\]
Then $F\in C^3$, $0\le F''\le1$, and $F''$ has Lipschitz constant
at most $3/4$. For $0<\eta<5/7$, take
$\widehat f_\eta=\eta F$, $g=x^2$, $h=g-\widehat f_\eta$, and
$x_0=\eta^{-1}-7/5$. The gap is one and the tail gradient is $\eta$;
the same travel bounds prove $\Omega(\varepsilon^{-2})$ for
$\eta=2\varepsilon$. Every minimizer is nondegenerate, although its
curvature $\eta$ is not bounded below uniformly. Thus local smoothness
does not by itself improve a uniform global entrance-time bound.

\subsection{An exact forcing barrier on scalar quadratics}

\begin{theorem}[Flat-curvature separation]
\label{thm:quadratic-separation}
Let $q>0$, $0<a<q$, and
\begin{equation}
 f_a(x)=\frac a2x^2,\qquad g(x)=\frac q2x^2,
 \qquad h(x)=\frac{q-a}{2}x^2,
 \qquad r=1-a/q.
 \label{eq:flat-quadratic}
\end{equation}
From $x_0\ne0$, UFB with $B_0=1/q$ reaches the exact solution in two
outer updates. At a nonstationary incumbent, the scalars admissible under
the Adaptive BDCA forcing test are exactly
\begin{equation}
 0\le\lambda\le\Lambda_a:=\frac{2(q-a)}{a+2\alpha},
 \qquad
 \min_{0\le\lambda\le\Lambda_a}\left|r-\frac aq\lambda\right|
 =\max\left\{0,r\frac{2\alpha-a}{2\alpha+a}\right\}.
 \label{eq:quadratic-envelope}
\end{equation}
A geometric controller accepts only trial-grid values in this interval.
The exact-root boost $(q-a)/a$ is admissible if and only if $a\ge2\alpha$.
For $a<\min\{q,2\alpha\}$ put
$\kappa_a=r(2\alpha-a)/(2\alpha+a)$. With the first pure DCA update,
\begin{equation}
 r\kappa_a^{N-1}\le |x_N|/|x_0|\le r^N\qquad(N\ge1).
 \label{eq:quadratic-powers}
\end{equation}
For relative gradient tolerance $0<\varepsilon<r$ this implies
\begin{equation}
 1+\left\lceil\frac{\log(r/\varepsilon)}{-\log\kappa_a}\right\rceil
 \le N^{\adbdca}(\varepsilon)
 \le\left\lceil\frac{\log(1/\varepsilon)}{-\log r}\right\rceil.
 \label{eq:quadratic-count}
\end{equation}
For fixed $q,\alpha$, the order is
$\Theta(a^{-1}\log(1/\varepsilon))$ as $a\downarrow0$, uniformly for
$0<\varepsilon\le\varepsilon_0<1$ once $a$ is sufficiently small.
\end{theorem}
\begin{proof}
The anchor is $y=rx$ and $d=-ax/q$. UFB's first unit correction is
accepted since $a/q<1<2(1-c)$, and $x_1=r^2x_0\ne0$. Its true pair
satisfies $q_0=as_0$, so scalar BFGS sets $B_1=1/a$ and the next unit
corrected point is zero. Expanding \eqref{eq:bdca-forcing} gives exactly the
interval in \eqref{eq:quadratic-envelope}. Minimizing the absolute affine
factor over this interval proves its second formula and the root test.
For $a<2\alpha$ the factor lies in $[\kappa_a,r]\subset(0,1)$;
the first update is $rx_0$, proving \eqref{eq:quadratic-powers} and
\eqref{eq:quadratic-count}. Finally,
$-\log r=a/q+O(a^2)$ and
$-\log\kappa_a=a(1/q+1/\alpha)+O(a^2)$.
\end{proof}

For $0<a<2\alpha$, the envelope is attained by the actual
doubling/halving controller when $q=2a+2\alpha$: then $\Lambda_a=2$, its first positive trial is optimal,
and every later accepted boost remains $2$. The root admissibility test
alone does not guarantee that another geometric trial grid hits the root.
Also, shrinking $\alpha$ with $a$, using slope Armijo instead of quadratic
forcing, or estimating scalar curvature changes the comparison.
This is a sharp result for a fixed forcing rule, not an obstruction to all
adaptive methods. Relative stopping is essential: with fixed $x_0$ and
$a\downarrow0$, a fixed absolute gradient tolerance may accept $x_0$.

\subsection{A degenerate minimum with a polynomial--logarithmic separation}

\begin{theorem}[The quartic separation]
\label{thm:quartic-separation}
Let $f(x)=x^4/4$, $h(x)=\tau x^2/2$, $g=f+h$, and $\tau,\alpha>0$.
For every Adaptive BDCA controller satisfying \eqref{eq:bdca-forcing},
if $0<x_0<\sqrt\alpha$, then
\begin{equation}
 x_k=\Theta(k^{-1/2}),\qquad |f'(x_k)|=\Theta(k^{-3/2}),\qquad
 N_\varepsilon^{\adbdca}=\Theta(\varepsilon^{-2/3}).
 \label{eq:quartic-bdca}
\end{equation}
For UFB, any $x_0>0$ and $C_0=B_0^{-1}\ge3x_0^2$ give positive iterates,
unit acceptance at every iteration, and
\begin{equation}
 \frac{x_{k+1}}{x_k}\to r_4,\qquad r_4^3+r_4^2=1,
 \qquad r_4=0.7548776662\ldots,
 \label{eq:quartic-factor}
\end{equation}
where $r_4\in(0,1)$ is the unique root. In particular,
\begin{equation}
 \lim_{\varepsilon\downarrow0}
 \frac{N_\varepsilon^{\ufb}}{\log(1/\varepsilon)}
 =\frac1{3|\log r_4|}=1.1853977167\ldots.
 \label{eq:quartic-ufb}
\end{equation}
\end{theorem}
\begin{proof}
The anchor solves $y^3+\tau y=\tau x$, so
$d=-y^3/\tau$ and $y=x-x^3/\tau+O(x^5)$.
For $t=-\lambda d\ge0$, convexity gives
$f(y-t)\ge f(y)-y^3t$. Acceptance implies
$\alpha t^2\le y^3t$, hence $0\le\lambda\le\tau/\alpha$.
Since $y^2<\alpha$,
$0<y(1-y^2/\alpha)\le x^+\le y<x$; the limit is zero.
Uniformly over accepted boosts,
\[
 x_{k+1}=x_k-c_kx_k^3+O(x_k^5),\qquad
 1/\tau\le c_k\le1/\tau+1/\alpha.
\]
Thus $x_{k+1}^{-2}-x_k^{-2}=2c_k+O(x_k^2)$ is eventually bounded
between positive constants, giving \eqref{eq:quartic-bdca}.

For UFB, $C_k\ge3x_k^2$ implies $0<x_{k+1}=y_k-y_k^3/C_k<y_k$.
On the correction segment $f''\le C_k$, so
$f(x_{k+1})\le f(y_k)-f'(y_k)^2/(2C_k)$; this proves unit Armijo.
The new secant is
$C_{k+1}=x_{k+1}^2+x_{k+1}y_k+y_k^2\ge3x_{k+1}^2$, closing
the induction. Monotonicity and the anchor inequality imply $x_k\to0$.
Set $a_k=y_k/x_k\to1$ and $t_k=x_k/y_{k-1}\in(0,1)$ for $k\ge1$.
The exact scalar secant gives
\[
 t_{k+1}=1-\frac{a_k^2t_k^2}{1+t_k+t_k^2}
         =F(t_k)+o(1),\qquad F(t)=\frac{1+t}{1+t+t^2}.
\]
The perturbation is uniform on $[0,1]$ and
$|F'(t)|=(2t+t^2)/(1+t+t^2)^2\le1/2$, since
$(1+t+t^2)^2-2(2t+t^2)=(1-t)^2+2t^3+t^4\ge0$.
The perturbed contraction therefore converges to the unique fixed point
$r_4$. Hence $x_{k+1}/x_k=a_kt_{k+1}\to r_4$, and
$\log|f'(x_k)|=3k\log r_4+o(k)$ proves \eqref{eq:quartic-ufb}.
\end{proof}

The factor $r_4$ is the classical scalar-secant factor for a root of
multiplicity three: $r^m+r^{m-1}=1$ with $m=3$ \citep{diez2003}.
The proof above transfers this factor through the DC-anchor perturbation
and establishes the comparison with Adaptive BDCA under fixed forcing. The Hessian at
the minimizer is zero, so this example belongs to the global DC class but
not the nondegenerate local theorem. It gives a strict complexity
separation while UFB itself converges Q-linearly.
The natural choice $C_0=\tau$ meets its condition whenever
$x_0\le\sqrt{\tau/3}$.

\subsection{An analytic reverse comparison and exact best cases}

\begin{proposition}[A two-step Adaptive BDCA advantage]
\label{prop:reverse}
For
\begin{equation}
 f(x)=\tfrac12x^2+\tfrac14x^4,\quad
 g(x)=2x^2+\tfrac14x^4,\quad h(x)=\tfrac32x^2,
 \quad B_0=\tfrac14,\quad x_0=\tfrac{41\sqrt2}{32},
 \label{eq:reverse}
\end{equation}
the adaptive controller's first pure DCA update followed by trial $2$
reaches the exact minimizer in two outer updates whenever $\alpha\le5/8$.
UFB accepts every unit trial, never terminates exactly, and satisfies
\begin{equation}
 N_\varepsilon^{\ufb}=\log_2\log(1/\varepsilon)+O(1)
 \quad\text{as }\varepsilon\downarrow0.
 \label{eq:reverse-count}
\end{equation}
The count holds for absolute or relative gradient targets with this fixed
initial point.
\end{proposition}
\begin{proof}
The DCA map solves $T(x)^3+4T(x)=3x$. Put $z=3\sqrt2/4$.
Direct substitution gives $T(x_0)=z$ and $T(z)=2z/3=\sqrt2/2$.
Thus Adaptive BDCA takes $x_1=z$ and its next trial is
$2z/3+2(-z/3)=0$. Its acceptance test is $\alpha/2\le5/16$.

UFB instead gives $x_1=15z/32>0$. The first unit decrease divided by
the magnitude of its directional slope is $76375/131072>1/2$,
so every $c<1/2$ accepts. Subsequently
$C_k=1+x_k^2+x_ky_{k-1}+y_{k-1}^2\ge1+3x_k^2$.
On positive correction segments this yields
$0<x_{k+1}<y_k<x_k$ and unit Armijo by the same curvature argument
as in Theorem~\ref{thm:quartic-separation}. Hence there is no finite
termination. The anchor ratio tends to $3/4$, and $C_k\to1$ implies
$x_{k+1}/x_k\to0$. The exact update then gives
\[
 \frac{x_{k+1}}{x_kx_{k-1}^2}\to\frac{27}{64},\qquad
 L_{k+1}=L_k+2L_{k-1}+O(1),\quad L_k=-\log x_k.
\]
For large $k$, bound the last remainder in absolute value by $M$.
The shifted sequences $L_k-M/2$ and $L_k+M/2$ are bounded below and
above by positive solutions of $u_{k+1}=u_k+2u_{k-1}$, respectively.
Its characteristic roots are $2,-1$, so $L_k=\Theta(2^k)$.
Since $f'(x_k)\sim x_k$, this is \eqref{eq:reverse-count}.
\end{proof}

The example is analytic, strongly convex, and uses a natural fixed initial
metric. It rules out instancewise dominance even for exact full BFGS,
without invoking memory loss, finite caps or numerical failure.

\paragraph{Best-case accounting.}
If $x_0$ already meets the target, the count is zero. Over the full class
allowing affine $h$, a nonstationary exact best case is one update: for
$h=0$ the DCA anchor itself solves the problem. A more informative matched
class has $g=q\norm{x}^2/2$, $\mu_h>0$, and $B_0=q^{-1}I$.
An anchor from a noncritical incumbent cannot be critical, by injectivity
of $\nabla h$.
If a first UFB point $z=y-(t/q)\nabla f(y)$, $0<t\le1$, were critical,
then
\[
 \frac qt\norm{z-y}^2
 =\langle\nabla f(y)-\nabla f(z),y-z\rangle
 \le(q-\mu_h)\norm{z-y}^2,
\]
a contradiction. Both methods therefore need at least two updates for
exact termination. Both attain this bound for $q=2$, $a=2/3$ in
\eqref{eq:flat-quadratic}, $x_0=\sqrt3$, and $\alpha\le1/3$.
Positive-tolerance stopping may occur after one update; exact termination
must not be substituted for that question.

\subsection{An attainable nonquadratic local order}

\begin{proposition}[Exact golden-ratio Q-order]
\label{prop:golden}
Let $f(x)=ax^2/2+b|x|^3/3$, $h(x)=\tau x^2/2$, $g=f+h$, with
$a,b,\tau>0$. For $x_0>0$ and $C_0\ge a+2bx_0$, UFB takes only unit
steps, remains positive, and with
$\kappa=\tau/(a+\tau)$, $K=b\kappa^2/a$ and
$\varphi=(1+\sqrt5)/2$ satisfies
\begin{equation}
 \frac{x_{k+1}}{x_kx_{k-1}}\to K,
 \qquad \frac{x_{k+1}}{x_k^\varphi}\to K^{1/\varphi}.
 \label{eq:golden}
\end{equation}
\end{proposition}
\begin{proof}
The anchor solves $(a+\tau)y+by^2=\tau x$, so
$0<y\le\kappa x$. The inequality $C_k\ge a+2bx_k$ implies
$0<x_{k+1}<y_k$, unit Armijo, and
$C_{k+1}=a+b(x_{k+1}+y_k)\ge a+2bx_{k+1}$.
Thus $x_k\to0$ and $C_k\to a$. The update gives
$x_{k+1}/x_k\le\kappa(1-a/C_k)\to0$, and for $k\ge1$ it is exactly
\[
 x_{k+1}=\frac{b y_k(x_k+y_{k-1}-y_k)}{a+b(x_k+y_{k-1})}.
\]
Since $y_k/x_k\to\kappa$ and $x_k/y_{k-1}\to0$, this proves the first
limit. Put $R_k=x_k/x_{k-1}^{\varphi}>0$. Then
$\log R_{k+1}=\log K-\varphi^{-1}\log R_k+o(1)$; the affine recurrence
has contraction modulus $1/\varphi$, giving the second limit.
\end{proof}

The golden-ratio order is classical for scalar secant iterations in the
simple-root regime \citep{diez2003}. Proposition~\ref{prop:golden}
transfers that order to the specified DC-corrected trajectory and gives
its exact Q-constant $K^{1/\varphi}$. Here $f''(0)=a>0$ and the Hessian
is Lipschitz. Even this stronger regularity does not make every UFB
trajectory Q-quadratic. This is an exact attainable rate, not a
worst-local-order theorem over all multidimensional full-BFGS instances.

\begin{figure}[htbp]
\centering\includegraphics[width=\linewidth]{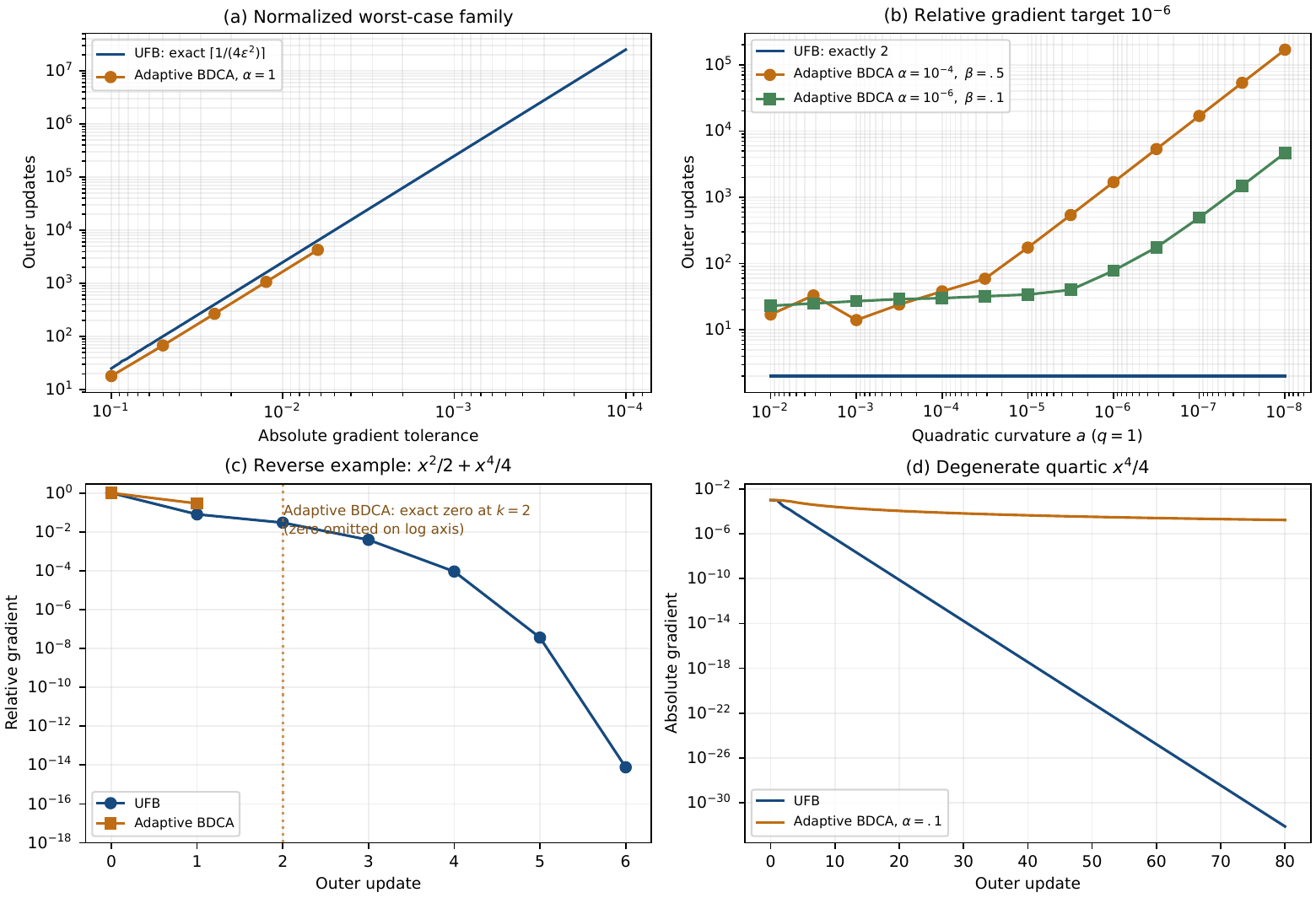}
\caption{Deterministic illustrations of the proved separations. (a) Exact
UFB and rational Adaptive BDCA counts on \eqref{eq:plateau}; the illustrative
$\alpha=1$ exposes the asymptotic slope at moderate tolerances.
(b) Scalar quadratics with $q=1$ and relative gradient target $10^{-6}$.
(c) The analytic reverse example; the exact zero of Adaptive BDCA is omitted from the
logarithmic axis. (d) The degenerate quartic with $\tau=1$, $x_0=.1$,
$C_0=1$ and Adaptive BDCA with $\alpha=.1$. These are formula checks, not runtime tests.}
\label{fig:sharp}
\end{figure}

\paragraph{Growth and global optimality.}
Let $f_*:=\inf_{x\in\mathbb R^n}f(x)>-\infty$ and $\mu>0$.
If $\nabla g$ is globally $L_g$-Lipschitz and
$\norm{\nabla f(x)}^2\ge2\mu(f(x)-f_*)$ at all incumbents, then the
DCA floor gives $\Delta_{k+1}\le\rho\Delta_k$, where
$\Delta_k=f(x_k)-f_*$ and
$\rho=1-\min\{2a_D\mu/L_g^2,1/2\}<1$.
Convexity of $h$ supplies
$f(z)\le f(x)+\nabla f(x)^\top(z-x)+L_g\norm{z-x}^2/2$.
Taking $z=x-\nabla f(x)/L_g$ gives
$\norm{\nabla f(x_k)}^2\le2L_g\rho^k\Delta_0$, hence a common
$O(\log(1/\varepsilon))$ bound on this smaller class with uniform growth.
In contrast, for $f=(x^2-1)^2$, $g=x^4+x^2+1$, $h=3x^2$, both methods
stop at $x_0=0$, whose objective gap is one. Global stationarity results
are therefore not guarantees of global minimization on the nonconvex class.

\section{Certificates before and after a correction}\label{sec:screen}
\subsection{When can one omit the anchor evaluation?}

For an expensive gradient, the principal expense in Algorithm~\ref{alg:ufb}
can be the evaluation at $y_k$ even when the first correction trial succeeds.
Suppose $g(x)=\tfrac12 x^\top P x$ up to an affine term, $P\succ0$, and
$f$ is twice differentiable with
\begin{equation}\label{eq:relative-bounds}
             aP\preceq \nabla^2 f(z)\preceq P,\qquad a\le1 .
\end{equation}
It suffices that the bounds hold on the relevant segments. Negative $a$
is allowed. Write $v=\nabla f(x)$, $w=v^\top P^{-1}v$ and
$y=x-P^{-1}v$. At a nonstationary $x$ consider a predictor $p=-Bv$.
A bound on \emph{how far the anchor can decrease} makes its unevaluated
value available as a comparison target.

\begin{proposition}[An anchor comparison from the incumbent]\label{prop:screen}
Put $b=-(1-a/2)w$. If
\begin{equation}\label{eq:screen}
 f(x+p)-f(x)\le \min\{b,c\,v^\top p\},
\end{equation}
then $f(x+p)\le f(y)$. The first threshold $b$ is attained by the anchor
difference on a quadratic with Hessian $aP$ and prescribed gradient $v$ at
$x$. A proposed $p$ can be discarded without an objective evaluation if
\[
 v^\top p+\tfrac a2 p^\top Pp>\min\{b,c\,v^\top p\}.
\]
For any sequence that takes a passing predictor and otherwise takes an
anchor followed by a value-safe correction, let $I_k=1$ on predictor
acceptance and zero otherwise. With $w_k=\|\nabla f(x_k)\|_{P^{-1}}^2$,
\begin{equation}\label{eq:weighted-complexity}
 \sum_{k=0}^{N-1}\big[1+(1-a)I_k\big] w_k
       \le 2(f(x_0)-f_{\inf}).
\end{equation}
In particular, if $A_N=\sum_{k<N} I_k$, the smallest $w_k$ on the prefix
is at most $2(f(x_0)-f_{\inf})/[N+(1-a)A_N]$.
\end{proposition}
\begin{proof}
The lower quadratic model at $x$, evaluated at $-P^{-1}v$, gives
$f(y)-f(x)\ge-w+aw/2=b$. At $p$ it gives the inexpensive rejection test.
The upper model at $x$, evaluated at the anchor, gives $f(y)-f(x)\le-w/2$.
On a passing step \eqref{eq:screen} guarantees a decrease of at least
$(1-a/2)w$. Summing the two branchwise estimates proves
\eqref{eq:weighted-complexity}. Equality in the lower model holds for
$f(z)=v^\top(z-x)+a\|z-x\|_P^2/2$ up to a constant. This last assertion
concerns the information used on the segment.
\end{proof}

\begin{algorithm}[htbp]
\caption{Screened UFB}\label{alg:screen}
\begin{enumerate}[label=\arabic*.,leftmargin=1.7em]
\item At $x$ test stationarity and form $p=-B\nabla f(x)$. For a descent
direction distinct from the anchor displacement, apply the inexpensive
rejection test in Proposition~\ref{prop:screen}.
\item If the candidate survives, test \eqref{eq:screen}. On acceptance set
$u=x$, $x^+=x+p$ and skip computation of the anchor state.
\item Otherwise form $u=y=T(x)$ and apply the unit-first UFB correction
at $u$ with the current metric, returning $u$ if necessary.
\item Store the admissible pair $s=x^+-u$, $q=\nabla f(x^+)-\nabla f(u)$.
A rejected predictor supplies no secant.
\end{enumerate}
\end{algorithm}

For an SPD quadratic with Hessian $H$, the exact Newton predictor passes
the value certificate precisely when
$v^\top H^{-1}v/w\ge 2-a$ (the Armijo inequality holds for $c<1/2$).
In a generalized eigenmode $Hz=\lambda Pz$ this becomes
$\lambda\le1/(2-a)$. Thus the test particularly favors directions in which
the DC majorizer overestimates curvature. It can reject the minimizer
itself in a high-curvature direction even when $a$ is the optimal uniform
lower bound. Conversely, ordinary Armijo need not protect the anchor
decrease. With $f(x)=x^2/2$, $P=2$ and $B=1/8$, the unit trial
$7x/8$ satisfies Armijo but has higher value than the anchor $x/2$.
The screen rejects that predictor and the unit correction from the anchor
returns $7x/16$.

\begin{corollary}[Local full-memory rate with two possible secant origins]
\label{cor:mixed}
Under the hypotheses of Theorem~\ref{thm:local-superlinear} and
\eqref{eq:relative-bounds}, Algorithm~\ref{alg:screen} with exact arithmetic,
full BFGS, uncapped search and no resets has the same local finite termination
or Q-superlinear convergence conclusion. All sufficiently late
\emph{accepted} updates use unit length relative to their chosen origin.
\end{corollary}
\begin{proof}
Let $u_k$ denote the origin used in the accepted update. It is either $x_k$
or $y_k$, so \eqref{eq:local-anchor-bound} gives
$\|u_k-x_*\|\le K\|x_k-x_*\|$. All accepted values are bounded by
$f(y_k)$ by Proposition~\ref{prop:screen}. The geometric prefix estimate
\eqref{eq:prefix-geometric} follows verbatim, with $y_k$ understood as the
mathematical anchor even when it was never evaluated. In the trapping
argument both possible origins lie within $K\delta\zeta^k$ of $x_*$.
With the metric bound for the preceding prefix, both their unit trials
and all reduced trials remain in the ball by \eqref{eq:sd-trapping-budget}.
For the actual nonzero pair the segment from $u_k$ to $x_{k+1}$ gives
$\epsilon_k\le\omega(K\delta\zeta^k)$. The same trace--logdet identity
therefore bounds the metrics and forces \eqref{eq:directional-consistency}
along the directions actually used. On a passing predictor the unit
step is already accepted. On a fallback subsequence this consistency
and the Taylor estimate in Theorem~\ref{thm:local-superlinear} imply
eventual unit Armijo acceptance at $y_k$. Along both subsequences
$\|x_{k+1}-x_*\|=o(\|u_k-x_*\|)$, proving the assertion.
\end{proof}

\subsection{A fixed column metric for Cauchy regression}\label{sec:cauchy-method}
Write $f(x)=\rho\|x\|^2/2+m^{-1}\sum_i\phi(a_i^\top x-b_i)$,
$\rho>0$, $\phi(t)=\tfrac12\log(1+t^2)$ and
$\sigma=\|A\|^2/m$. Since
$\phi''(t)=(1-t^2)/(1+t^2)^2\in[-1/8,1]$ with minimum at $t^2=3$,
\[
 (\rho-\sigma/8)I\preceq\nabla^2 f(x)\preceq(\rho+\sigma)I .
\]
For $P=\nu I$, $\nu\ge\rho+\sigma$, one may use
$a=[\rho-(\nu-\rho)/8]/\nu$ without a new spectral calculation.
The implementation rounds the lower curvature down by an additional
$32$ machine epsilons in relative metric units. This is a floating-point
implementation of an exact-arithmetic certificate. Independent evaluation
of the actual anchor and the accepted point audits every measured branch.

The quasi-Newton base in this family uses
\begin{equation}\label{eq:column-scale}
 D_{jj}=\rho+m^{-1}\sum_i A_{ij}^2,\quad B^{(0)}=\gamma D^{-1},
 \qquad \gamma=\clip\!\left(\frac{s^\top q}{q^\top D^{-1}q},
 10^{-8},10^8\right).
\end{equation}
The column sums require one pass over $A$ per solve, charged in the time.
$D$ is the diagonal of a curvature upper-bound matrix. We use it to scale
directions and keep $P$ for the DCA map and the stopping test. In particular,
the proof never requires $\nabla^2 f\preceq D$. SciPy L-BFGS (the unconstrained use of SciPy's L-BFGS-B implementation)
works in $z=D^{1/2}x$ and explicitly tests the original $P$-residual.
Unit-first L-BFGS starts Armijo backtracking at one at the current iterate,
uses the same $D$ and correction-pair filter, and omits the anchor check.
The comparison with Screened UFB measures the time difference between these two policies.

\begin{proposition}[A Cauchy step for which the safeguard matters]\label{prop:cauchy-failure}
Let $n=3$, let each row of $A$ be $(1,1,1)$, take $b=0$ and $0<\rho<1$,
and start from $x=t\mathbf1$, $t>0$. Choose $P=(\rho+3)I$ and the empty
column-scaled memory $B=D^{-1}=(\rho+1)^{-1}I$. Set
$\kappa=(\rho+3)/(\rho+1)$. For $0<c<1-\kappa/4$ and halving
backtracking, incumbent-based unit-first Armijo accepts the half step
for all sufficiently small $t$. If $z$ denotes this point, then
\[
   \frac{f(z)-f(0)}{f(T(x))-f(0)}=\Theta(t^{-4}).
\]
Algorithm~\ref{alg:screen} returns a point of value at most $f(T(x))$.
The assertion concerns one update with the specified initialization.
\end{proposition}
\begin{proof}
Here $\sigma=3$ and the origin is the unique global minimizer, since
$f$ is a sum of nonnegative terms with $\rho>0$. On the chosen line
$\nabla f(x)=t[\rho+3/(1+9t^2)]\mathbf1$ and
$T(x)=27t^3\mathbf1/[(\rho+3)(1+9t^2)]$.
The trial $x-\alpha D^{-1}\nabla f(x)$ equals
$[(1-\alpha\kappa)t+O(t^3)]\mathbf1$.
Moreover $f(t\mathbf1)=\tfrac32(\rho+3)t^2+O(t^4)$.
To leading order Armijo holds when $\alpha\kappa<2(1-c)$ and fails
when $\alpha\kappa>2(1-c)$. Since $2<\kappa<3$, the full trial fails
and the half trial passes strictly under the stated bound on $c$.
Its linear coefficient is nonzero. The two objective gaps have orders
$t^2$ and $t^6$, which proves the ratio. Proposition~\ref{prop:screen}
and the fallback search give the asserted value protection.
\end{proof}

\subsection{A two-value certificate after a successful correction}
\label{sec:extrapolation}

The preceding test acts at the incumbent. A second use of DC structure arises after a successful correction. If component values are cheap, one can certify an extension of that correction. The experiments below use the unextended step.
Let $u=y+b$ satisfy $\Delta=f(y)-f(u)>0$. For $\eta\ge0$ put
$z_\eta=u+\eta b$ and
$E_g(\eta)=g(z_\eta)-(1+\eta)g(u)+\eta g(y)$.

\begin{proposition}[A sharp two-value DC bound]
\label{prop:value-certificate}
If $h$ is $\mu_h$-strongly convex, then
\begin{equation}
 f(z_\eta)-f(u)
 \le-\eta\Delta+E_g(\eta)
       -\frac{\mu_h}{2}\eta(1+\eta)\norm{b}^2.
 \label{eq:value-certificate}
\end{equation}
Given the entire function $g$, the two endpoint values of $f$, and only
the stated convexity information on $h$, this bound is sharp for $b\ne0$.
If $g$ is quadratic with Hessian $Q$ and
$M=b^\top(Q-\mu_h I)b>0$, the best nonnegative certificate parameter is
\begin{equation}
 \eta_*=(\Delta/M-1/2)_+.
 \label{eq:eta-star}
\end{equation}
For $\Delta>M/2$ its guaranteed decrease beyond $u$ equals
$(\Delta-M/2)^2/(2M)$.
\end{proposition}
\begin{proof}
Apply convexity of $h-\mu_h\norm{\cdot}^2/2$ to
$u=(z_\eta+\eta y)/(1+\eta)$ and rearrange. This gives
$h(z_\eta)\ge(1+\eta)h(u)-\eta h(y)+
\mu_h\eta(1+\eta)\norm{b}^2/2$, proving the bound. Equality holds for
$h(z)=\mu_h\norm z^2/2+a^\top z+c_0$ with $a,c_0$ chosen to match the
two endpoint values. In the quadratic case the right-hand side is
$-\eta(\Delta-M/2)+M\eta^2/2$; minimize this scalar quadratic.
\end{proof}

The sharpness assertion is restricted to the stated information. Extra
gradients or observations can exclude the extremizer. If one also demands
global lower boundedness, it is admissible, for example, when
$Q-\mu_hI\succ0$; without such a condition that extra restriction can
change sharpness. For quadratic $g$ and a globally bounded-below $f$,
$\Delta>0$ itself excludes $M\le0$, because \eqref{eq:value-certificate}
would otherwise force values to $-\infty$ along the ray.

For quadratic $g$, after a successful unit correction, use a fixed cap
on $\eta_*$ and retain the extension only if its evaluated
value is no larger than $f(u)$. The final actual correction supplies the
secant. Bounded, value-safe extension preserves the local full-BFGS result
proved above. Near a Newton step, $\Delta$ can be close to half the true
curvature energy while $M$ uses a much larger DC upper curvature; the
certificate may then decline extension. It is a sufficient test, and its
failure does not establish that every extension is unhelpful.

\section{Matched stationarity, objective quality and computational cost}
\label{sec:experiments}

\subsection{Models, decompositions, and experimental design}

We distinguish a 50-case structural suite from a prospectively specified
24-case confirmation. All instances are generated, with released generation
code, seeds, solver settings, endpoint arrays, traces, and timing records. The purpose is
to test when fewer DC updates repay the extra correction work. These two suites evaluate UFB with a scalar or structured reference scale. A separate implementation study below uses the same models and compares UFB with Screened UFB on additional dense Cauchy regressions.

The structural suite contains seven families, two size/difficulty profiles,
and three seeds, giving 42 primary cases, plus eight Allen--Cahn cases.
Primary dimensions are $128$ and $512$, except deconvolution, which uses
$512$ and $2048$. The primary seeds are $20261,20287,20323$.
For quadratics the seeds change only coordinate signs; they are not
independent spectral difficulties. Condition numbers are $10^2$ and $10^5$,
with largest eigenvalue $0.8$ and $Q=I$.

\begin{table}[htbp]
\centering\small
\begin{tabularx}{\linewidth}{@{}lXl@{}}
\toprule
Family & Objective & Exact anchor cost \\
\midrule
Two-eigenvalue / spread quadratic
& $\frac12\sum_i a_ix_i^2$; two values / geometric spectrum & $O(n)$ \\
Logistic regression
& $\frac\rho2\|x\|^2+\frac1m\sum_i\log(1+e^{a_i^\top x})$ & Scalar metric \\
Robust Cauchy regression
& $\frac\rho2\|x\|^2+\frac1{2m}\sum_i\log(1+(a_i^\top x-b_i)^2)$ & Scalar metric \\
Cauchy deconvolution
& $\frac12\|Ax-b\|^2+\frac\lambda2\sum_i\log(1+x_i^2)$ & FFT solve \\
RBM energy
& $\frac12\|x-c_0\|^2-\sum_i\log(1+e^{a_i^\top x+b_i})$ & Scalar metric \\
Separable quartic
& $\sum_i[\kappa_ix_i^4/4+(\mu_i-\ell_i)x_i^2/2-b_ix_i]$ & $n$ cubic inverses \\
\bottomrule
\end{tabularx}
\caption{Primary model families. ``Scalar metric'' describes the additional
anchor solve; gradient and matrix--vector work is still charged.}
\label{tab:numerical-models}
\end{table}

The two quadratic families, the two regressions, RBM and deconvolution use $g(x)=x^\top Qx/2$, $h=g-f$, and
$T(x)=x-Q^{-1}\nabla f(x)$, with $Q=I$ for quadratics. The other quadratic-anchor families use
analytic curvature bounds inflated by $\iota=1.000001$.
For the regressions, $m=4n$, $\sigma=\|A\|^2/m$, and
$Q=\iota(\rho+\sigma/4)I$ for logistic loss or
$Q=\iota(\rho+\sigma)I$ for robust loss. Mild/difficult profiles use
$\rho/\sigma=0.1/0.001$ and $0.2/0.005$, respectively.
RBM uses $Q=\iota I$, $m=4n$, and $\|A\|=1.5/3$;
deconvolution uses $Q=\iota(A^\top A+\lambda I)$,
$\lambda=0.1/0.4$, and blur condition parameters $32/1024$.
Dense spectral estimates used to construct the generated instances are
shared setup, reported separately. The reference metric is $P=Q$.
For the quartic,
$g=\sum_i(\mu_ix_i^2/2+\kappa_ix_i^4/4)$,
$h=\sum_i(\ell_ix_i^2/2+b_ix_i)$, and $P=\operatorname{diag}(\mu_i)$;
the anchor solves $\mu_i y_i+\kappa_i y_i^3=\ell_i x_i+b_i$.
The parameters satisfy $\mu_i\in[0.7,1.3]$, $\kappa_i\in[0.15,0.7]$,
$b_i\in[-0.12,0.12]$, and $\ell_i/\mu_i\in[0.25,0.8]$ or $[1.2,3.5]$,
with independent uniform draws and start $x_0=0.25\,\mathcal N(0,I)$.
The remaining data and Gaussian draws are specified by the released generation code and seeds.

The Allen--Cahn energy on a periodic square grid is
\begin{equation}\label{eq:numerical-allen-cahn}
 f(x)=\frac12x^\top Lx+\frac\tau4\sum_i(x_i^2-1)^2-b^\top x,
\end{equation}
where $L$ is the five-point graph Laplacian with diffusion weight $\kappa$.
Use
\[
 g(x)=\frac q2\|x\|^2+\frac\tau4\sum_i x_i^4+\frac{\tau n}{4},\qquad
 h(x)=\frac12x^\top[(q+\tau)I-L]x+b^\top x.
\]
Then $qy_i+\tau y_i^3=[(q+\tau)x-Lx+b]_i$ and $P=qI$.
We set $\tau=1$, $q=\max\{0.25,8\kappa-\tau+0.25\}$, and
$\kappa=0.1$ or $1$, so both components are strongly convex.
There is no continuum mesh-size rescaling. The structural suite uses
$16^2$ and $32^2$ grids with seeds $31013,31033,31051,31069$.

The prospective confirmation fixes two new seeds, $40111,40127$, for each
of the five nonquadratic primary families, and $50111,50123$ for
Allen--Cahn. It uses dimensions $128/512$, deconvolution dimensions
$1024/4096$, and grids $32^2/64^2$, respectively. All 24 cases, four
methods, reporting rules, source hashes, and budgets were frozen before
any optimization outcome of that confirmation. The subsequent implementation study reuses these cases explicitly and reports its new cases separately.

\subsection{Controls, common stopping, and reproducibility}

UFB uses seven correction secants, slope Armijo
with $c=10^{-4}$ and $\beta=1/2$, and base scaling
$\gamma P^{-1}$ with $\gamma\in[10^{-8},10^8]$.
A pair is retained when $s^\top q>10^{-12}\|s\|\|q\|$.
This is a fixed-memory implementation; the full-BFGS local theorem is not
used as a rate guarantee for it. Adaptive BDCA takes its first step as pure
DCA, starts the next trial at two, and doubles after two unreduced successes.
The default parameters are $(\alpha,\beta)=(10^{-4},1/2)$.
A second setting, $(10^{-6},0.1)$, was selected from eight configurations
using 56 development cases: maximize stationary count, then qualified count,
then minimize geometric mean time. All settings had counts $48/56$ on both
criteria. The sensitivity analysis was initiated after inspection of the
structural-suite results, although its choice used only development data.
For this reason the structural comparison is exploratory. The prospective and Cauchy comparisons use the selected Adaptive BDCA setting.

The prospective suite compares UFB, Adaptive BDCA, SciPy L-BFGS
(SciPy's L-BFGS-B implementation run without bounds) and Newton--CG
\citep{scipylbfgsb,scipynewtoncg}. Both smooth controls work in the same
coordinates $z=P^{1/2}x$. SciPy L-BFGS uses memory seven, zero internal gradient
and value tolerances, and up to 40 line-search tests. Newton--CG uses
analytic products with
$P^{-1/2}\nabla^2 f(x)P^{-1/2}$, $c_1=10^{-4}$, $c_2=0.9$, and zero
internal step tolerance. Twelve independent finite-difference and symmetry
checks validated these products before freezing. No dense Hessian is formed.
Custom searches allow 80 trials before a value-safe anchor fallback.
All methods have a common budget of 3000 outer updates and the stopping test
\begin{equation}\label{eq:numerical-stop}
 R(x)=\frac{\sqrt{\nabla f(x)^\top P^{-1}\nabla f(x)/n}}
 {\max\{1,\sqrt{\nabla f(x_0)^\top P^{-1}\nabla f(x_0)/n}\}}
 \le10^{-6}.
\end{equation}
Callbacks impose this test on both SciPy solvers. Terminal values and
gradients are recomputed independently in the original coordinates.
A stationary endpoint is \emph{qualified} if
\begin{equation}\label{eq:numerical-quality}
 f(x)\le f_{\mathrm{best}}+10^{-7}\max\{1,|f_{\mathrm{best}}|\},
\end{equation}
where $f_{\mathrm{best}}$ is the best observed stationary value among the
methods on that case. This is a relative quality criterion, not a global
optimality certificate.

Three deterministically shuffled timing replays use one BLAS thread.
Median solver time includes line searches, secant construction, metric
actions, finite checks, cache refreshes, and the final check; shared model
setup and trace serialization are separate. All compared timings come from
the same measurement stage. Function values, gradients, anchor solves,
forward/adjoint products, FFT pairs, Laplacian products, and Hessian--vector
products are counted separately. The environment is Python 3.12.14,
NumPy 2.3.5, SciPy 1.17.0 on Linux x86-64.

\subsection{Coverage, matched cost, and the limits of the advantage}

\begin{table}[htbp]
\centering\small
\begin{tabular}{@{}lrrr@{}}
\toprule
Method & Primary (42) & Allen--Cahn (8) & Prospective (24)\\
\midrule
Adaptive BDCA (default) &36/33&8/5&---\\
Adaptive BDCA (selected) &36/34&8/5&24/21\\
DCA-direction slope Armijo &36/33&8/5&---\\
SciPy L-BFGS &42/37&8/6&24/21\\
Newton--CG &---&---&24/22\\
\textbf{UFB} &\textbf{42/41}&\textbf{8/8}&\textbf{24/23}\\
\bottomrule
\end{tabular}
\caption{Stationary/qualified counts at the common tolerance. SciPy L-BFGS and Newton--CG use the reference coordinates. A dash denotes
an untested control, not a failure. Every attempted case is included.}
\label{tab:numerical-coverage}
\end{table}

\begin{table}[htbp]
\centering\small
\begin{tabular}{@{}llrrrr@{}}
\toprule
Suite and comparator & Criterion & Cases & Time & Updates & Gradients\\
\midrule
Primary: Adaptive BDCA & Qualified &34&0.5871&0.3208&0.6466\\
Allen--Cahn: Adaptive BDCA & Qualified &5&0.9058&0.5789&1.1360\\
Prospective: Adaptive BDCA & Qualified &21&0.8087&0.4709&0.9351\\
Prospective: SciPy L-BFGS & Qualified &21&1.1527&0.6155&1.1233\\
Prospective: Newton--CG & Qualified &21&0.9948&1.3569&2.2210\\
\midrule
Prospective: Adaptive BDCA & Stationary &24&0.8470&0.4912&0.9734\\
Prospective: SciPy L-BFGS & Stationary &24&1.1960&0.5902&1.0641\\
Prospective: Newton--CG & Stationary &24&0.9999&1.2675&2.0497\\
\bottomrule
\end{tabular}
\caption{Geometric means of UFB/comparator ratios on the stated common
subset; lower is better. Coverage is reported separately in
Table~\ref{tab:numerical-coverage}. Adaptive BDCA uses the selected setting. SciPy L-BFGS and Newton--CG use the reference coordinates.}
\label{tab:numerical-cost}
\end{table}

On the structural primary suite, UFB is faster than Adaptive BDCA on 30
of 34 common-qualified cases, with a 1.70-fold geometric-mean speedup.
The six Adaptive BDCA stationarity failures are ill-conditioned quadratics, retained
in the coverage table rather than assigned artificial finite time ratios.
Removing sign-equivalent quadratic repetitions leaves 42 cases across the
structural suite: UFB has counts $42/41$, Adaptive BDCA $40/35$, and the
common-qualified time ratio is $0.6969$ on 35 cases.
The structural Allen--Cahn all-stationary ratio is $0.9675$ on eight cases,
with gradient ratio $1.2280$: improved quality coverage does not imply a
decisive timing gain. Against SciPy L-BFGS, the structural common-qualified
ratios are $1.0797$ on 36 primary cases and $1.8069$ on six Allen--Cahn cases.

The prospective confirmation gives a smaller, independently tested
advantage over Adaptive BDCA. UFB achieved a 1.24-fold speedup on 21 common-qualified cases, using approximately half as many outer updates and almost the same gradient work. UFB is faster on 16 of those 21 cases. It has the largest qualified
count, but is 15.3\% slower than SciPy L-BFGS on their matched subset and
essentially tied with Newton--CG. Newton--CG uses 1565 charged
Hessian--vector products over all 24 cases; UFB uses none. These results
support a useful DC-specific alternative, not uniform superiority over
smooth optimization methods.

\begin{figure}[htbp]
\centering\includegraphics[width=\linewidth]{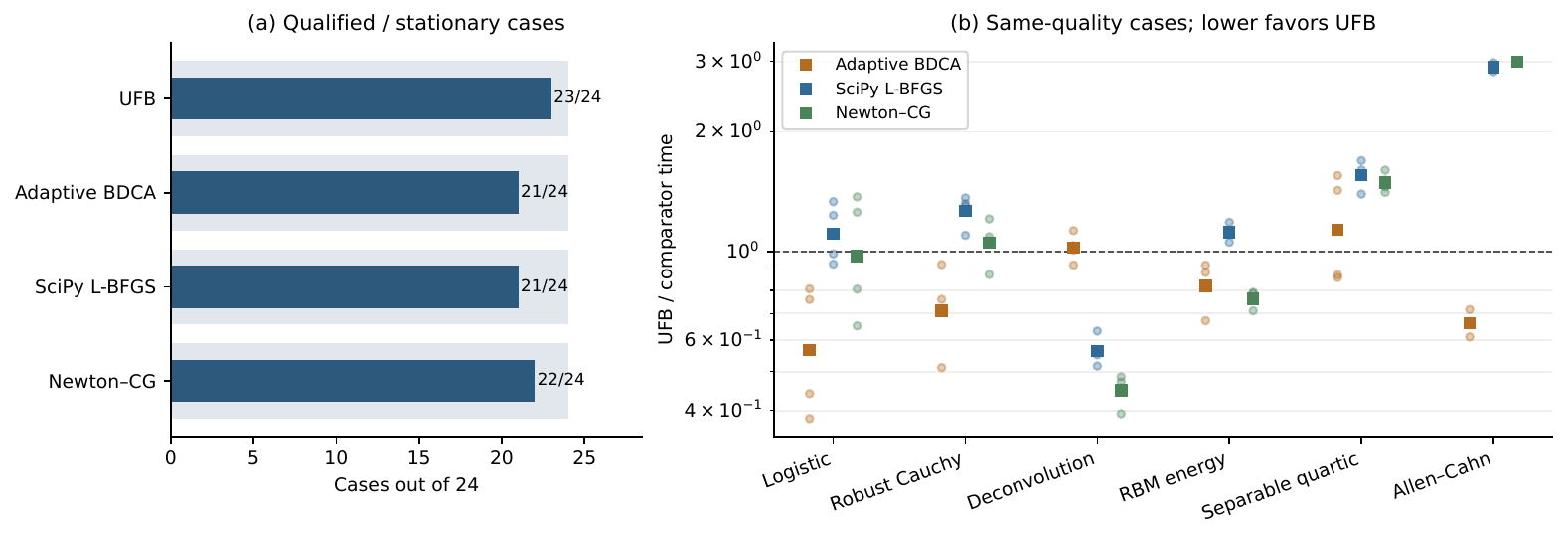}
\caption{Prospective confirmation with reference scaling $P$ and the selected Adaptive BDCA setting. Left: qualified (dark) and stationary
(light) counts. Right: individual matched-quality time ratios (circles)
and their family geometric means (squares). There are four cases per family;
the common-qualified subsets can be smaller.}
\label{fig:prospective-comparison}
\end{figure}

A matched implementation audit of these same seeds isolates software cost.
On the 21 common-qualified cases versus SciPy L-BFGS, the reference implementation of UFB
used 448 outer steps, 946 gradients and 982 value evaluations. SciPy L-BFGS
used 722 steps and 840 evaluations of each kind. UFB accepted 425 of 448
unit trials. Compiled two-loop recursion, reuse of polynomial trial
differences and common improvements to objective kernels gave a matched
time ratio of $0.826$ for the two tuned solvers, with UFB taking the
same number of iterations on every instance. For the dense robust
regression the ratio remained $1.077$ on four cases. This motivates the
operator and scaling experiments below.

Cauchy deconvolution is a different model from dense Cauchy regression.
In a separate diagnostic, a real orthonormal Fourier representation
reduced SciPy L-BFGS from 201 to 75 FFT-pair equivalents
over four cases, preserving 52 iterations. UFB with tuned kernels used 29 steps and
103 pairs and had a time ratio of $0.731$ against this stronger control.
The general dense-regression implementation below cannot exploit that
diagonalization. On Allen--Cahn, outcomes also depend on the basin.
For the weak-coupling seeds $50111$ and $50123$, the lowest observed
energies were attained by UFB and Newton--CG, respectively.

The difficult separable quartics permit a direct global reference.  Write
$\phi_i(t)=\kappa_i t^4/4+(\mu_i-\ell_i)t^2/2-b_it$ and
\[
 \mathcal R_i=\{t\in\mathbb R:
       \kappa_i t^3+(\mu_i-\ell_i)t-b_i=0\},\qquad
 f_{\mathrm{glob}}=\sum_i\min_{t\in\mathcal R_i}\phi_i(t).
\]
Indeed, $\kappa_i>0$ makes each coordinate coercive, so its global minimum
is attained at a real stationary root; separability then gives the displayed
identity.  Enumerating those roots yields Table~\ref{tab:quartic-global}.
This is a post-hoc diagnostic: the frozen observed-quality masks and timing
subsets are unchanged.  The identity is exact, but the reported root
enumeration uses double precision and is not an interval certificate.
The gaps demonstrate that qualification need not mean proximity to a global
minimum, even when all methods satisfy the common stationarity test.

\begin{table}[htbp]
\centering\small
\begin{tabular}{@{}rrrr@{}}
\toprule
Seed & Best observed stationary value & Global reference & Relative gap\\
\midrule
40111 & $-814.407462865$ & $-860.346203838$ & $5.34\%$\\
40127 & $-868.091944683$ & $-906.313812378$ & $4.22\%$\\
\bottomrule
\end{tabular}
\caption{Post-hoc global references for the prospective difficult quartics
($n=512$). Relative gap is
$(f_{\mathrm{best}}-f_{\mathrm{glob}})/\max\{1,|f_{\mathrm{glob}}|\}$.
The qualification rule remains~\eqref{eq:numerical-quality}.}
\label{tab:quartic-global}
\end{table}

\paragraph{Memory and evidence checks.}
At $m=7$, $n=4096$, the three stored secant arrays require 672 KiB in
binary64. A dense $n\times n$ array would use 128 MiB. Model data are
additional. Both limited-memory solvers have $O(mn)$ storage.
In a structural-suite ablation, carrying the step and using all-leg
secants, or using consecutive-anchor secants with unit trials, both gave
$42/38$ stationary/qualified primary cases against $42/41$ for
correction-only UFB. Over the original four-arm and structural evidence,
independent formulas re-evaluated 496 saved endpoints. The 1,488 timing
replays have recorded match flags. Their individual endpoint arrays were
not retained. The following measurements have a separate source and timing record.

\subsection{Dense Cauchy regression at matched scaling}\label{sec:measure-cauchy}
There are two independent implementation choices. Column scaling changes
the base of the two-loop recursion and therefore may change iterates.
A matrix panel changes the order in which the same forward and adjoint
operations are executed. For a step $s$, each panel computes its portion
of $As$, forms the new residual $t$, and immediately accumulates its
contribution to $A^\top[t/(1+t^2)]$. The target panel size is 256 KiB.
The resulting gradient can be reused if a unit trial passes. When a trial
fails, its speculative gradient is charged and subsequent backtracks reuse
the stored $As$. SciPy L-BFGS and Unit-first L-BFGS can use the same panels
and pay for the same column-scale setup. An alternative implementation
uses two full BLAS products and delays the gradient until acceptance.

The six reference Cauchy cases have seeds $40111,40127,70139$ at each
of $(n,m)=(128,512)$ and $(512,2048)$. Four additional seeds
$91307,91333,91411,91513$ are tested at both sizes. A size extension
uses $n=768$, $m=3072$ with seeds $98257,98317$ in the difficult regime.
A separate development seed $617$ supplied initial code checks.
All 11 timed configurations on these 16 generated cases use one warm-up
and 11 replays each, with every method occupying every position once per
case. The other 30 cases of the two six-family cohorts have eight replays
per timed arm. Measurements use one pinned CPU and one BLAS thread.
The external timer includes model-specific setup inside the solver,
the column sums, all trials, and final recomputation. Shared instance
generation and offline audits are excluded. We take the median by case and
method and report the geometric mean of paired ratios. The best stationary
value for the qualification test is taken across all measured paths and
the four reference methods on that case.

\begin{table}[htbp]\centering\small
\begin{tabular}{@{}lrrrrr@{}}\toprule
Numerator / denominator & Initial & Further & New & Larger & All \\
Cases & 4 & 2 & 8 & 2 & 16 \\\midrule
UFB (columns) / UFB (scalar) & 0.531 & 0.557 & 0.505 & 0.311 & 0.487 \\
Screened UFB / UFB (scalar) & 0.430 & 0.422 & 0.394 & 0.193 & 0.371 \\
Screened UFB / SciPy L-BFGS & 0.958 & 0.922 & 0.920 & 0.881 & 0.925 \\
Screened UFB / Unit-first L-BFGS & 1.078 & 0.949 & 1.054 & 1.007 & 1.040 \\
\midrule
Wins over SciPy L-BFGS (Screened UFB) & 2/4 & 2/2 & 7/8 & 2/2 & 13/16 \\
\bottomrule\end{tabular}

\caption{Geometric means of paired time ratios. Initial and Further are the two reference cohorts. New uses fresh seeds at the original sizes, and Larger uses fresh cases at $n=768$. All methods use column scaling except UFB (scalar). The last row counts time wins for Screened UFB over SciPy L-BFGS. All methods qualify on every case.}
\label{tab:cauchy-timing}
\end{table}

\begin{figure}[htbp]\centering
\includegraphics[width=.96\linewidth]{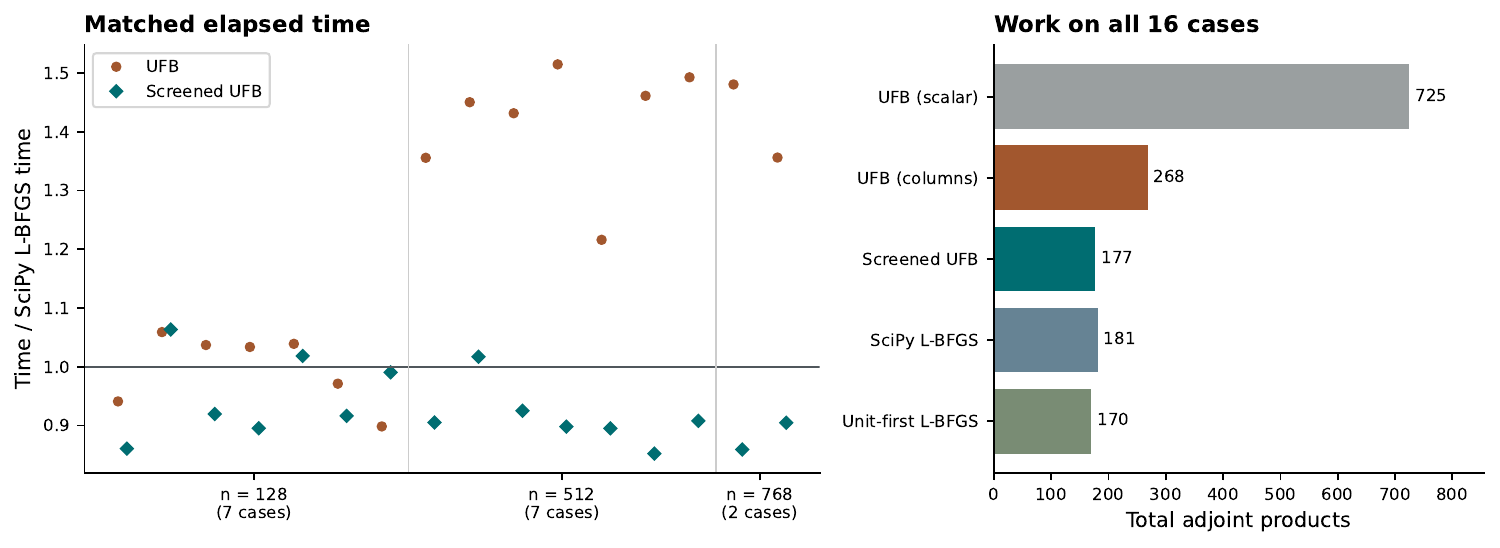}
\caption{Each symbol on the left represents one dense regression case,
in seed order within each dimension. The common denominator is SciPy L-BFGS. The right panel counts expensive adjoints,
including speculative gradients on unsuccessful predictions.}
\label{fig:cauchy-cost}
\end{figure}

\paragraph{Which change reduces work?}
UFB with scalar scaling took 343 outer steps and 725 gradients across
16 cases. UFB with column scaling used 118 steps and 268 gradients.
Its geometric mean time ratio was $0.487$ against the scalar baseline.
SciPy L-BFGS also benefits from scaling, with a ratio of $0.434$ against its own
scalar baseline. By contrast, changing the matrix access schedule at fixed
scalar UFB scaling gave a ratio of $1.016$ and retained all iteration
counts. In separate warm operator measurements at $n=512$, median
$Av$ and $A^\top v$ calls took $0.099$ and $0.114$ ms, respectively.
Reducing their \emph{number} accounts for the main improvement. For Screened UFB, the
panel-to-split ratio was $1.007$ across all sizes.

\paragraph{What does the predictor buy?}
Screened UFB accepted 133 of 137 unit predictions and explicitly computed
four anchors and used 177 gradients across 16 solves, including setup,
terminal checks and rejected trials. UFB with column scaling used 268 gradients.
Screened UFB had a time ratio of $0.762$ against UFB with column scaling and $0.371$ against UFB with scalar scaling. The ratio
against SciPy L-BFGS was $0.925$ (13/16 time wins). The ratio of
summed case medians against SciPy L-BFGS was $0.908$. Re-evaluating every skipped
or explicit anchor from scratch gave $f(x^+)\le f(T(x))$ on all 137
updates. All 16 runs passed both endpoint tests. A constructed
single-active-feature Cauchy instance exercised fallback under a tight
stationarity tolerance.

At $n=512$, seed 40127, UFB with scalar scaling used 34 steps, 71 adjoints and
21.40 ms. UFB with column scaling used eight steps, 18 adjoints and
6.07 ms. Screened UFB used ten steps, 12 adjoints and 4.25 ms.
SciPy L-BFGS used nine steps, 12 adjoints and 4.18 ms on this case.
Unit-first L-BFGS was faster still at 4.05 ms. Over all 16 cases
it used 170 gradients, and Screened UFB was $1.040$ times as expensive
(4/16 time wins). The observed time difference includes the different line-search policies.
An offline check found that all 138 steps of Unit-first L-BFGS in these generated
runs also met the actual anchor floor. All four rejected predictors
would have met that floor as well. The certificate was conservative on
these data. The correlated-feature example in
Proposition~\ref{prop:cauchy-failure} exhibits the complementary case.
At $\rho=0.1$ and $t=0.05$, the values of the ordinary half step,
anchor and screened endpoint are approximately $1.668\cdot10^{-3}$,
$5.27\cdot10^{-6}$ and $8.82\cdot10^{-7}$, respectively.
This constructed example is excluded from all timing summaries.
Joint resampling of the timing rounds within each of these fixed cases
gives descriptive 2.5--97.5 percentile intervals of $[0.910,0.943]$
against SciPy L-BFGS and $[1.025,1.063]$ against Unit-first L-BFGS.

\paragraph{Adaptive BDCA and Newton--CG on the same regressions.}
A separate four-way timing block uses eight balanced replays per arm and
case, the same stopping norm and the same 16 regressions. Adaptive BDCA uses the selected parameters, scalar quadratic forcing and the same exact
DC map. Newton--CG uses analytical Hessian--vector products, with
either the reference coordinates or the same column coordinates as the
quasi-Newton solvers. Each arm has access to the same panel-based
evaluation when its interface requests a fresh value and gradient.
All 16 endpoints qualify for each comparator. Screened UFB's geometric
mean time ratios are $0.239$ against Adaptive BDCA, $0.355$
against reference-scaled Newton--CG and $0.709$ against column-scaled
Newton--CG, with 16/16 wins in each comparison. Screened UFB uses 137
outer steps in total versus 1,045, 98 and 86, respectively. Column-scaled
Newton--CG requires fewer outer steps but also computes 157 Hessian--vector
products. These times come from the same four-way block. The 11-way
ablation in Table~\ref{tab:cauchy-timing} supplies the L-BFGS comparisons.

\paragraph{Consequences for the six-family comparison.}
Using Screened UFB on dense Cauchy regression and UFB with tuned kernels elsewhere gives a time ratio against SciPy L-BFGS of $0.797$ on the 21 common-qualified
cases from 24 reference instances (14/21 wins). On the additional 12
six-family instances, ten share qualified endpoints, and the ratio is
$0.859$ (7/10 wins). The corresponding ratios of summed medians are
$0.924$ and $0.989$. Using UFB throughout, with column scaling on dense Cauchy regression, gives $0.829$ and $0.908$ by geometric mean. These ratios use
a dedicated six-family timing run and SciPy L-BFGS.
The Adaptive BDCA and Newton--CG times in Table~\ref{tab:numerical-cost}
belong to their own matched reference run. The extension covers generated
matrices and exact anchors. The benchmark does not isolate dimension
from conditioning or establish a population-wide ranking.

\section{Conclusions}
The DC anchor provides a quantitative decrease even when the secant metric
is inaccurate. For exact, full-memory UFB this decrease localizes the
secants near a nondegenerate minimizer, and square-Dini regularity makes
their squared curvature defects summable. This yields eventual unit
acceptance and Q-superlinear convergence. The scalar constructions show
why no uniform advantage over scalar boosting follows. Curvature learning
can finish a flat quadratic in two steps and improve the order on a
degenerate quartic, while a specified Adaptive BDCA controller can win
on an analytic strongly convex example.

For a quadratic DC component, a lower model bounds the improvement the
uncomputed anchor could have made. A predictor that clears this threshold
earns the same DC safeguard and the acceptance-dependent estimate
\eqref{eq:weighted-complexity}. The local full-BFGS proof extends because
each secant begins at the point from which its accepted direction was
computed. In practice, column scaling and avoiding extra adjoint products
bring the largest gains on dense Cauchy regression. In the six-family confirmation, UFB used $19.1\%$ less time than Adaptive BDCA on 21 jointly qualified cases. In the dense Cauchy study, Screened UFB was faster than Adaptive BDCA on all 16 regressions, with a geometric mean time ratio of $0.239$. Its time ratios against SciPy L-BFGS and Unit-first L-BFGS were $0.925$ and $1.040$, respectively, with column scaling shared across these three quasi-Newton methods. Every measured Unit-first L-BFGS step happened to satisfy the anchor decrease. Proposition~\ref{prop:cauchy-failure} gives a correlated Cauchy regression where its first accepted step misses that decrease by an arbitrarily large objective-gap factor.
An accurate predictor, inexpensive certification and a useful fallback
are distinct requirements. Performance on real data, practical lower
curvature bounds for nonquadratic anchors, and local rates for fixed
memory remain open.
\section*{Declarations}
\noindent\textbf{Funding.}
The author received no specific funding for this work.

\smallskip\noindent\textbf{Competing interests.}
The author declares no competing interests relevant to this work.

\smallskip\noindent\textbf{Data and code availability.}
The data and Python code used in the numerical experiments are
available from the corresponding author upon reasonable request.

\smallskip\noindent\textbf{Use of generative artificial intelligence.} 
During the preparation of this work, the author used ChatGPT primarily for language editing, LaTeX formatting, and assisting with experimental code. All mathematical arguments and proofs were independently developed and manually verified by the author. The author takes full responsibility for the accuracy, originality, and integrity of the final content.
\FloatBarrier
\bibliographystyle{plainnat}
\bibliography{references}
\end{document}